\documentclass[11pt]{article}
\usepackage{amsmath}
\usepackage{cases}
\usepackage{mathrsfs}
\usepackage{bm}
\usepackage{bbm}
\usepackage{amsthm}
\usepackage[xetex]{graphicx}
\usepackage{epstopdf}
\usepackage{amssymb,enumerate}
\usepackage{graphicx}
\usepackage{latexsym}
\usepackage{newunicodechar}
\usepackage{xcolor}
\usepackage{booktabs}
\usepackage{array}
\usepackage{multirow}
\usepackage{booktabs}
\usepackage{tabularx}
\usepackage{multirow}
\usepackage[table]{xcolor}
\usepackage{array}
\usepackage{caption}
\usepackage{cite}
\newcolumntype{L}{>{\raggedright\arraybackslash}X}

\newtheorem{thm}{Theorem}

\newtheorem{lem}{Lemma}

\newtheorem{hyp}{Hypothesis}
\newtheorem{defn}{Definition}
\theoremstyle{remark}
\newtheorem{rem}{Remark}

\makeatletter

\newcommand{\Rmnum}[1]
{expandafter\@slowromancap\romannumeral#1@}
\makeatother
\numberwithin{figure}{section}
\allowdisplaybreaks[4]
\begin{document}
	\title{\Large\bfseries Topology Identification of Stochastic Complex Networks under Aperiodic Intermittent Adaptive Control\par}
	\author{YuXin Yang,\,\,\,Ji Shu\thanks{Corresponding author. \textit{E-mail addresses}: 2045348190@qq.com(Y.Yang),shuji@sicnu.edu.cn(J.Shu).},\,\,\,Ping Huang,\,\,\,WenXi Yi\small\\
		\textit{School of Mathematical Sciences}\\ 
		\textit{ Sichuan Normal University, Chengdu 610066, PR China}\small}
	
	\date{}
	\maketitle
	{\begin{center}
			\begin{minipage}{6.0in}
				{\textbf{Abstract:} This paper investigates topology identification of stochastic multi-weighted complex networks(SMWCNs) based on generalized outer synchronization. Based on the drive–response network framework, an aperiodic intermittent adaptive control(AIAC) scheme and topology parameter updating laws are designed. By combining the graph-theoretic method with stochastic analysis techniques, sufficient criteria are established to guarantee the mean-square exponential stability and almost surely exponential stability of the error network. Under an appropriate linear independence condition, the unknown topological structures are proved to be successfully identified. Finally, a numerical example is provided to verify the effectiveness and validity of the theoretical results.}
			\end{minipage}
	\end{center}}
	\section{Introduction}
	\indent
	\par
	Since the emergence of the Watts-Strogatz small-world network\cite{ref1} and the scale-free network\cite{ref2}, research on complex networks has been widely applied to signal propagation, intelligent transportation, energy systems and cyber-physical security\cite{ref3,ref4,ref5,ref6}. Network topology characterizes the connections and interaction strengths among nodes and plays a key role in determining synchronization, stability, propagation behavior, and collective dynamics. Most existing studies assume that the network topology is completely known and investigate network dynamics on this basis\cite{ref7,ref8,ref9,ref10}. In practical systems, however, connections among nodes are often unavailable and may even vary over time because of limited observations, environmental changes, and system complexity. Therefore, accurately recovering unknown connections and their coupling strengths from network dynamics has become an important problem in complex network research\cite{ref11,ref12,ref13}.
	
	To recover unknown topologies, various network topology identification methods have been developed, including compressive sensing, dynamical correlation analysis, Bayesian networks, Granger causality test, and synchronization-based adaptive identification methods\cite{ref14,ref15,ref16,ref17,ref18,ref19}. Among them, synchronization-based methods construct a response network and design appropriate controllers and topology parameter updating laws to estimate the unknown topology while synchronizing the response network with the drive network. These methods have received considerable attention because of their simple control structures and ease of implementation\cite{ref20,ref21,ref22,ref23,ref24,ref25}. Most existing studies use complete outer synchronization, which requires the corresponding nodes in the drive and response networks to exhibit identical dynamical behavior.However, when the drive nodes are high-dimensional or have complicated dynamics, constructing an identical response network increases both computational and implementation costs. Generalized outer synchronization establishes a functional relationship between the states of the two networks through a prescribed mapping, allowing the drive and response networks to have different node dimensions and dynamical structures. In this way, a low-dimensional response network with simple dynamics can be used to identify the unknown topology of a high-dimensional drive network with complicated dynamics. Recently, several studies have considered topology identification under generalized synchronization\cite{ref26,ref27,ref28,ref29}. Nevertheless, the network models considered therein remain relatively simple and cannot adequately reflect the diversity of connection patterns and coupling interactions in practical networks. Therefore, it is necessary to study topology identification under generalized synchronization for more general complex network models.
	
	Most existing studies on topology identification of complex networks focus on single weight\cite{ref20,ref21,ref22,ref30,ref31}. In practical networks, by contrast, nodes often interact through multiple channels. For example, cities can be connected simultaneously by roads, railways, and airlines, while individuals may maintain colleague, friendship, and family relationships at the same time. Each type of connection can be regarded as one weight. Thus, multi-weighted networks can describe different connection patterns and their interaction strengths more accurately\cite{ref32,ref33,ref34,ref35,ref36,ref37,ref38}. In recent years, several studies have addressed synchronization and topology identification of multi-weighted networks. However, most of them employ linear coupling functions or identical inner-coupling structures, and studies simultaneously considering nonlinear coupling functions and heterogeneous inner-coupling matrices remain limited. Therefore, this paper incorporates both nonlinear coupling functions and heterogeneous inner-coupling matrices into the network model.
	
	In addition to different coupling forms, environmental uncertainty is also an important factor affecting network dynamics. Many existing studies on synchronization and topology identification are based on deterministic models\cite{ref21,ref30,ref31,ref35}. Practical networks, however, are inevitably affected by small random disturbances, such as environmental fluctuations and noise, which can be described by stochastic differential equations driven by Brownian motion\cite{ref39}. Moreover, component failures, abrupt disturbances, and environmental changes may cause a network to switch randomly among several environmental modes. Continuous-time Markov chain provides a useful way to describe this situation\cite{ref40,ref41}. Time delays are also widespread in communication networks, neural networks, and engineering control systems because of limited signal transmission speeds and information-processing capabilities, and they may induce oscillations, instability, or other undesirable dynamical behavior. Most related studies consider constant delays\cite{ref20,ref23,ref24,ref25,ref34,ref36,ref37}. In comparison, time-varying delays changes over time, which can describe the actual operation of a network more accurately. Although stochastic disturbances, Markov switching, and time-varying delays have been investigated separately, results that simultaneously address these factors remain limited. Accordingly, this paper aims to identify the unknown topology of stochastic multi-weighted complex networks(SMWCNs) with time-varying delays and Markov switching under generalized outer synchronization.
	
	To achieve synchronization between the drive and response networks and identify the unknown topology, appropriate controllers are usually introduced into the response network. Most studies employ continuous control, under which the controller operates during the whole control process. Intermittent control applies control inputs only over certain time intervals and can therefore reduce the control cost effectively\cite{ref36,ref42,ref43}. Among intermittent control strategies, periodic intermittent control\cite{ref42} requires the control intervals to repeat with a fixed period, which limits its practical applicability. In contrast, aperiodic intermittent control does not require the control and rest intervals to occur periodically and thus provides greater flexibility\cite{ref36,ref43}. Furthermore, adaptive control can adjust the control gains online according to synchronization errors and reduce the dependence on preset  control parameters. Therefore, this paper adopts an aperiodic intermittent adaptive control(AIAC) strategy to achieve generalized synchronization and topology identification of drive-response networks while reducing the control cost.
	
	The Lyapunov method is widely used to study synchronization and topology identification of complex networks, and its key step is to construct an appropriate global Lyapunov function for the error system. However, the model considered in this paper simultaneously involves multiple weights, nonlinear coupling, different inner-coupling matrices, stochastic disturbances, time-varying delays, Markov switching, and the AIAC. It is difficult to construct a global Lyapunov function directly. To overcome this difficulty, the graph-theoretic method is introduced\cite{ref44}. By this method, a global Lyapunov function for the whole network can be constructed through a weighted sum of vertex Lyapunov functions. It should be noted that most existing studies on stochastic topology identification employ continuous control and use the stochastic LaSalle's invariance principle(SLIP) to establish parameter convergence \cite{ref45,ref46}. In contrast, during the rest intervals of the AIAC, negative feedback temporarily disappears, and hence the SLIP cannot be applied directly. To solve this problem,  this paper combines the graph-theoretic method with stochastic analysis to establish generalized synchronization of drive-response networks and obtain the identification criteria of SMWCNs with time-varying and Markov switching under the AIAC.
	
	Motivated by the above discussion, this paper investigates generalized outer synchronization and topology identification of SMWCNs with time-varying delays and Markov switching under the AIAC. The main contributions of this article are summarized as follows.
	
	1. A more general SMWCNs is established. On this basis, a generalized outer synchronization relationship between drive and response networks with different node dimensions is established through a non-square mapping. An AIAC and the corresponding topology parameter updating laws are designed, allowing the control gains to be adjusted online according to the synchronization errors.
	
	2. By combining the graph-theoretic method with stochastic analysis, a global Lyapunov function is constructed for the error network, and its almost sure exponential stability is established. Accordingly, generalized outer synchronization between the drive and response networks is achieved, and the topology identification criteria are derived.
	
	3. Numerical simulations are conducted using four-dimensional hyperchaotic Lorenz and Lü systems as the drive-node dynamics and three-dimensional Lorenz and Lü systems as the corresponding response-node dynamics, thereby verifying the validity of the theoretical results.
	
	The rest of this paper is organized as follows. Section 2 presents the network model and necessary preliminaries. Section 3 develops the AIAC and topology parameter updating laws and establishes the synchronization and topology identification criteria. Section 4 verifies the theoretical results through numerical simulations. Section 5 concludes the paper.
	\par

	\section{Preliminaries}
	\indent
	\par
	In this section, we first introduce some mathematical notations used throughout the paper. We then present the model description and mathematical preliminaries including necessary hypotheses, definitions and lemmas to facilitate the derivation of theoretical results. \par

	\subsection{Notations}
	\indent
	\par
	Let $\mathbb{R}^n$ denote the $n$-dimensional Euclidean space and $\mathbb{R}^{n\times m}$ the set of $n\times m$ real matrices. The superscript $^\top$ denotes the transpose of a vector or a matrix. $|\cdot|$ represents the Euclidean norm for vectors or the trace norm for matrices. Let $(\Omega,\mathcal{F},\{\mathcal{F}_t\}_{t\geqslant 0},\mathbb{P})$ be a complete probability space with a filtration $\{\mathcal{F}_t\}_{t\geqslant 0}$ satisfying the usual conditions (i.e., it is right continuous and $\mathcal{F}_0$ contains all $\mathbb{P}$-null sets). $\mathbb{E}[\cdot]$ denotes the mathematical expectation. $\mathbb{B}(\cdot)$ are scalar standard Brownian motions defined on this space.  $\mathbb{L}^p(\mathbb{R}_+;\mathbb{R}_+)$ represents the family of positive random variables $y$ such that $\mathbb{E}|y|^p<\infty$. Denote by $C([-\overline{\tau},0];\mathbb{R}^n)$ the space of continuous functions $x:[-\tau,0]\to\mathbb{R}^n$ with norm $\|X\|=\sup_{-\overline{\tau}\leqslant s\leqslant 0}|X(s)|$. $C_{\mathcal{F}_0}^b([-\overline{\tau},0];\mathbb{R}^n)$ denotes the family of $\mathcal{F}_0$-measurable $C([-\overline{\tau},0];\mathbb{R}^n)$-valued bounded random variables. $C^{2,1}(\mathbb{R}^m\times\mathbb{R_+}\times\mathcal{S};\mathbb{R_+})$ is the family of all nonnegative function $V_i(x,t,k)$ on $\mathbb{R}^m\times\mathbb{R_+}$ that are twice continuously differentiable in $x$ and once differentiable in t for each $k(k\in\mathcal{O})$. Define $\mathcal{N}=\{1,2,\dots,n\}$, $\mathcal{S}=\{1,2,\dots,s\}$, and $\mathcal{O}=\{1,2,\dots,\imath\}$. Furthermore, we define a continuously differentiable vector map $\phi:\mathbb{R}^n\to\mathbb{R}^m$ which maps a vector $x=(x_1,x_2,\dots,x_n)^\top$ to $y=\phi(x)=(y_1,y_2,\dots,y_m)^\top$. Then the Jacobian matrix of the map $\phi$ is defined as:\par
	\[
	\mathcal{D}\phi(x) = 
	\begin{pmatrix}
		\dfrac{\partial y_1}{\partial x_1} & \dfrac{\partial y_1}{\partial x_2} & \cdots & \dfrac{\partial y_1}{\partial x_n} \\
		\dfrac{\partial y_2}{\partial x_1} & \dfrac{\partial y_2}{\partial x_2} & \cdots & \dfrac{\partial y_2}{\partial x_n} \\
		\vdots & \vdots & \ddots & \vdots \\
		\dfrac{\partial y_m}{\partial x_1} & \dfrac{\partial y_m}{\partial x_2} & \cdots & \dfrac{\partial y_m}{\partial x_n}
	\end{pmatrix}.
	\]
	
	Let $r(t)(t \geqslant 0)$ be a right-continuous Markov chain defined on the probability space, taking values in the finite state space $\mathcal{O}$, with generator $\Upsilon = (\rho_{kl})_{\imath \times \imath}$ such that for $\Delta > 0$,
	\[
	\mathbb{P}\{r(t + \Delta) = l \mid r(t) = k\} = 
	\begin{cases} 
		\rho_{kl} \Delta + o(\Delta), & k \neq l, \\
		1 + \rho_{kk} \Delta + o(\Delta), & k = l,
	\end{cases}
	\]
	where $\rho_{kl} \geqslant 0$ for $k \neq l$ is the transition rate from $l$ to $k$, and $\rho_{kk} = -\sum\limits_{k \neq l} \rho_{kl}$. The upper bound of $\rho_{kl}(k,l\in \mathcal{O})$ is $\rho^*$. Moreover, it is assumed that the Markov chain $r(\cdot)$ is independent of the Brownian motion $\mathbb{B}(\cdot)$.\par

	\subsection{Model description}
	\indent
	\par
	Consider a SMWCNs with time-varying delays and Markov switching, which is defined by\par 
	\begin{equation}
		\begin{aligned}
			\label{eq.1}
			\mathrm{d}x_{i}(t)=&\Biggl[f_{i}(x_{i}(t),r(t))+\sum_{m\in\mathcal{S}}C_m(r(t))\sum_{j\in\mathcal{N}}a^{(m)}_{ij}\Gamma^{(m)}_1H^{(m)}(x_j(t),x_j(t-\tau_m(t)),r(t))\Biggr]\mathrm{d}t\\&+\sum_{m\in\mathcal{S}}\delta^{(m)}_{i}(x_i(t),x_i(t-\tau_m(t)),r(t))\mathrm{d}\mathbb{B}(t),~~i\in \mathcal{N},
		\end{aligned}
	\end{equation}\\
	\begin{figure}[htpb]
		\centering
		\includegraphics[width=17cm]{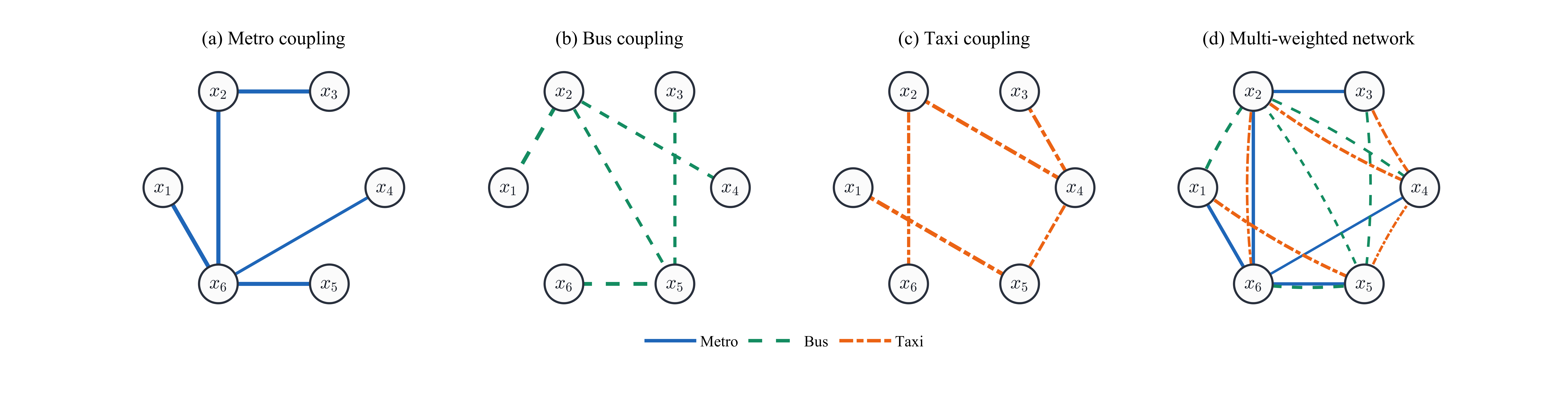}
		\vspace{-0.5cm}
		\caption{A schematic representation of a multi-weighted transportation network with six locations, where metro, bus, and taxi connections represent three different types of weighted couplings.}
		\label{fig.w}
	\end{figure}
	in which $x_i$ represents the state vector of the $i$-th node, $f_i: \mathbb{R}^n \times \mathcal{S} \to \mathbb{R}^n$ represents the dynamical behavior of the $i$-th node, $C_m: \mathcal{O}\to \mathbb{R_+}$ is the coupling strength of the $m$-th coupling type, $H^{(m)}: \mathbb{R}^n \times \mathbb{R}^n \times \mathcal{S} \to \mathbb{R}^n$ denotes the coupling effect from other vertices to the $i$-th node under the $m$-th coupling type, $\delta_i: \mathbb{R}^n\times\mathbb{R}^n\times\mathcal{S}\to\mathbb{R}^n$ denotes the noise intensity function of the $i$-th node, $\Gamma_1$ is the inner coupling matrix, $\tau_m(t): \mathbb{R}_+ \to [-\overline{\tau}, 0]$ is a differentiable function representing the time-varying delay, $\mathbb{B}(t)$ is a standard $l$-dimensional Brownian motion defined on the probability space, and constant $a_{ij}^{(m)} > 0$ denotes the coupling from node $j$ to node $i$ under the $m$-th coupling type. $a_{ij}^{(m)} = 0$ if and only if no coupling from node $j$ to node $i$. To better understand multi-weighted network model, Fig \ref{fig.w} presents a transportation network comprising six locations, in which metro, bus and taxi connections represent three types weighted couplings acting on the same vertex set.\par
	It is worth noting that the topological structure of network \eqref{eq.1} is generally unknown. In order to identify its true topology, we adopt the drive-response synchronization scheme and take network \eqref{eq.1} as the drive network. Accordingly, we construct the corresponding response network with adaptive controllers as follows:
	\begin{equation}
		\begin{aligned}
			\label{eq.2}
			\mathrm{d}y_{i}(t)=&\Biggl[g_{i}(y_{i}(t),r(t))+\sum_{m\in\mathcal{S}}C_m(r(t))\sum_{j\in\mathcal{N}}b^{(m)}_{ij}(t)\Gamma^{(m)}_2H^{(m)}(y_j(t),y_j(t-\tau_m(t)),r(t))+u_i(t)\Biggr]\mathrm{d}t\\&+\sum_{m\in\mathcal{S}}\delta^{(m)}_{i}(y_i(t),y_i(t-\tau_m(t)),r(t))\mathrm{d}\mathbb{B}(t),~~i\in \mathcal{N},
		\end{aligned}
	\end{equation}\\
	where $y_i$ is the state vector of the $i$-th node, $g_i: \mathbb{R}^m \times \mathcal{S} \to \mathbb{R}^m$ represents the dynamical behavior of the $i$-th node, $\Gamma_2$ denotes the inner coupling matrix, $b^{(m)}_{ij}(t)$ is the estimation of the unknown coupling $a^{(m)}_{ij}$ in network \eqref{eq.1}, and $u_i(t)$ is an AIAC for the $i$-th node. \par
	\begin{rem}
		First, unlike the single-weighted network models considered in \cite{ref20,ref21,ref22,ref30,ref31}, the model studied in this paper incorporates multiple coupling channels, allowing different connection patterns to be represented by distinct topology matrices.
		Second, the model simultaneously considers nonlinear
		couplings involving both current and delayed states, as well as heterogeneous inner-coupling matrices. It includes as special cases the linear couplings considered in \cite{ref30,ref31} and the settings in
		\cite{ref32,ref33,ref34,ref35,ref36,ref37,ref38}, where inner coupling is either not considered or assumed to be identical. Finally, many related studies consider deterministic models \cite{ref21,ref30,ref31,ref35} or constant delays \cite{ref20,ref23,ref24,ref25,ref34,ref36,ref37}, whereas the present model simultaneously incorporates Brownian disturbances, Markov switching, and time-varying delays.
	\end{rem}
	Let $e_i(t)=y_i(t)-\phi_i(x_i(t))$, $\widetilde{g_i}(e_i(t),r(t))=g_{i}(y_{i}(t),r(t))-g_i(\phi_i(x_i(t)),r(t))$, $\widetilde{H}^{(m)}(e_j(t),e_j(t-\tau_m(t)),r(t))=H^{(m)}(y_j(t),y_j(t-\tau_m(t)),r(t))-H^{(m)}(\phi_j(x_j(t)),\phi_j(x_j(t-\tau_m(t))),r(t))$. Then the error dynamical networks between \eqref{eq.1} and \eqref{eq.2} can be expressed by\par 
	\begin{equation}
		\begin{aligned}
			\label{e_i(t)}
			\mathrm{d}e_i(t)=&\mathrm{d}y_i(t)-\mathrm{d}(\phi_i(x_i(t)))\\
			&\hspace{-12pt}=\Biggl[g_{i}(y_{i}(t),r(t))+\sum_{m\in\mathcal{S}}C_m(r(t))\sum_{j\in\mathcal{N}}b^{(m)}_{ij}(t)\Gamma^{(m)}_2H^{(m)}(y_j(t),y_j(t-\tau_m(t),r(t))+u_i(t)\\
			&-\mathcal{D}\phi_i(x_i)f_{i}(x_{i}(t),r(t))-\mathcal{I}_i(t,r(t))\\
			&-\mathcal{D}\phi_i(x_i)\Bigl(\sum_{m\in\mathcal{S}}C_m(r(t))\sum_{j\in\mathcal{N}}a^{(m)}_{ij}\Gamma^{(m)}_1H^{(m)}(x_j(t),x_j(t-\tau_m(t)),r(t))\Bigr)\Biggr]\mathrm{d}t\\
			&+\sum_{m\in\mathcal{S}}h^{(m)}_{i}(e_i(t),e_i(t-\tau_m(t)),r(t))\mathrm{\mathbb{B}}(t),~~i\in \mathcal{N},
		\end{aligned}
	\end{equation}\\
	for $a=1,2,\cdots,m$,the a-th component of the It$\hat{o}$ correction is\\
	\begin{align*}
		\mathcal{I}_{ia}(t,r(t))=&\dfrac{1}{2}\sum_{u=1}^{d}\Bigg[\Bigl(\sum_{m\in\mathcal{S}}\delta^{(m)}_{iu}(x_i(t),x_i(t-\tau_m(t)),r(t))\Bigr)^{\top}\\
		&\times\mathcal{D}^2\phi_{ia}(x_i)\Bigl(\sum_{m\in\mathcal{S}}\delta^{(m)}_{iu}(x_i(t),x_i(t-\tau_m(t)),r(t))\Bigr)\Bigg],
	\end{align*}
	where $h^{(m)}_{i}(e_i(t),e_i(t-\tau_m(t)),r(t))=\delta^{(m)}_{i}(y_i(t),y_i(t-\tau_m(t)),r(t))-\mathcal{D}\phi_i(x_i)\delta^{(m)}_i(x_i(t),x_i(t-\tau_m(t)),r(t))(m\in\mathcal{S})$. \par
	For any initial condition $e_{0}\in C_{\mathcal{F}_{0}}^{b}
	([-\bar{\tau},0];\mathbb{R}^{nm})$ and $r(0)=k_{0}\in\mathcal{S}$, suppose that the coefficients of error system \eqref{e_i(t)} satisfy the standard conditions 
	for the existence and uniqueness of its solution \cite{ref40}. Then, system \eqref{e_i(t)} admits a 
	unique solution $e(t;e_{0},k_{0})$, which is denoted by $e(t)$ for simplicity. For $V_i(e_i(t),t,k)\in C^{2,1}
	(\mathbb{R}^{m}\times\mathbb{R}_{+}\times\mathcal{S};
	\mathbb{R}_{+})$, the differential operator $\mathcal{L}$ 
	associated with system (3) is defined as follows:
	\begin{align*}
		\label{LV}
		\mathcal{L}V_i(e_i(t),t,k)\triangleq&\dfrac{\partial{V_i(e_i(t),t,k)}}{\partial{e_i}}\\
		&\times\Biggl[g_{i}(y_{i}(t),k)+\sum_{m\in\mathcal{S}}C_m(k)\sum_{j\in\mathcal{N}}b^{(m)}_{ij}(t)\Gamma^{(m)}_2H^{(m)}(y_j(t),y_j(t-\tau_m(t),k)+u_i(t)\\
		&-\mathcal{D}\phi_i(x_i)f_{i}(x_{i}(t),k)-\mathcal{I}_i(t,k)\\
		&-\mathcal{D}\phi_i(x_i)\Bigl(\sum_{m\in\mathcal{S}}C_m(k)\sum_{j\in\mathcal{N}}a^{(m)}_{ij}\Gamma^{(m)}_1H^{(m)}(x_j(t),x_j(t-\tau_m(t)),k)\Bigr)\Biggr]\\
		&+\dfrac{\partial{V_i(e_i(t),t,k)}}{\partial{t}}\\
		&+\dfrac{1}{2}tr\Bigg[\Bigl(\sum_{m\in\mathbb{S}}h^{(m)}_{i}(e_i(t),e_i(t-\tau_m(t)),k)\Bigr)^{\top}\dfrac{\partial^2V_i(e_i(t),t,k)}{\partial e^2_i}\\
		&\times\Bigl(\sum_{m\in\mathbb{S}}h^{(m)}_{i}e_i(t),e_i(t-\tau_m(t)),k\Bigr)\Bigg]\\
		&+\sum_{l\in\mathbb{O}}\rho_{kl}V_i(e_i(t),t,l),
	\end{align*}\par
	in which
	\begin{align*}
		&\dfrac{\partial{V_i(e_i(t),t,k)}}{\partial{e_i}}=\Biggl(\dfrac{\partial{V_i(e_i(t),t,k)}}{\partial{e_{i1}}},\dfrac{\partial{V_i(e_i(t),t,k)}}{\partial{e_{i2}}},\cdots,\dfrac{\partial{V_i(e_i(t),t,k)}}{\partial{e_{im}}}\Biggr)\\&\dfrac{\partial^2V_i(e_i(t),t,k)}{\partial e^2_i}=\Biggl(\dfrac{\partial^2{V_i(e_i(t),t,k)}}{\partial{e_{{iq}}}\partial{e_{{is}}}}\Biggr)_{m\times m}.
	\end{align*}\par
	For the purpose of recovering the time-varying coupling structures of network \eqref{eq.1} based on generalized outer synchronization, some useful definition, hypotheses and lemmas are provided as follows \cite{ref28,ref33,ref36,ref40,ref43,ref44}.\par
	\begin{defn}
		\label{Def.1}
		Let $\phi_i$:$R^n\to R^m$($i=1,2,\cdots,n$) be continuously differentiable vector map. Network \eqref{eq.1} is said to achieve generalized outer synchronization with network \eqref{eq.2}, if\par 
		\begin{equation*}
			\lim_{t \to \infty}\sum_{i=1}^{N}|(y_i(t)-\phi_i(x_i(t)))|=0.
		\end{equation*}
	\end{defn}
	\begin{defn}
		\label{Def.2}
		The unknown topological structures $(\mathcal{G},(a^{(m)}_{ij})_{n\times n})$ of the drive network \eqref{eq.1} are identified successfully with probability one if it holds that for $i,j\in\mathcal{N} , m\in\mathcal{S}$\par
		\begin{equation*}
			\lim_{t \to \infty}|b^{(m)}_{ij}(t)-a^{(m)}_{ij}|=0 .
		\end{equation*}
	\end{defn}
	
	\begin{hyp}
		\label{hyp.1}
		For any $m\in\mathcal{S}$, suppose that $\tau_m(t)$ is a bounded differential function with $0\leqslant\tau_m(t)\leqslant\bar{\tau}$, $0\leqslant \dot{\tau_m}(t)\leqslant \varepsilon_m<1$, where $\varepsilon_m$ is a constant. Denote $\overline{\varepsilon}=\max\limits_{m\in\mathcal{S}}\{\varepsilon_m\}$.
	\end{hyp}
	\begin{hyp}
		\label{hyp.2}
		For each $i\in\mathcal{N}$, suppose that $g_i(\cdot)$ is continuous and there exist a positive constant $\alpha_i$ satisfying the following inequality:\par
		\begin{equation*}
			|g_i(z_1)-g_i(z_2)|\leqslant\alpha_i|z_1-z_2|, ~~z_1,z_2\in\mathbb{R}^m.
		\end{equation*}
	\end{hyp}
	\begin{hyp}
		\label{hy.5}
		For the nonlinear vector function $H^{(m)}(\cdot)$, there exist a nonnegative constant $\beta^{(m)}$ such that for any $m\in\mathcal{S}$, $k\in\mathcal{O}$, \par 
		\begin{equation*}
			|H^{(m)}(x,y,k)-H^{(m)}(\overline{x},\overline{y},k)|\leqslant\beta^{(m)}(|x-\overline{x}|+|y-\overline{y}|), ~~x,y,\overline{x},\overline{y}\in\mathbb{R}^m.
		\end{equation*}
	\end{hyp}
	\begin{hyp}
		\label{hyp.3}
		For all $i\in\mathcal{N}$, $m\in\mathcal{S}$, assume that the function $h^m_i(\cdot)$ is bounded, and exist nonnegative constants $\xi^m_i$, $\varsigma^m_i$ satisfying\par 
		\begin{equation*}
			trace((h^m_i)^\top(h^m_i))\leqslant 2\xi^m_ie^{\top}_i(t)e_i(t)+2\varsigma^m_ie^{\top}_i(t-\tau_m(t))e_i(t-\tau_m(t)).
		\end{equation*}
	\end{hyp}
	\begin{hyp}
		\label{hyp.4}
		 $\{\Gamma^{(m)}_1H^{(m)}(x_j(t),x_j(t-\tau_m(t)),r(t))\}^n_{j=1}$ is linearly independent on the orbit $\{x_j(t)\}^n_{j=1}$ of the outer synchronization manifold $\{\phi_i(x_i(t))=y_i(t)\}^n_{i=1}$ for each $j\in\mathcal{N}$, $m\in\mathcal{S}$, $k\in\mathcal{O}$, respectively.
	\end{hyp}
	\begin{lem}\textup{\cite[Th. 2.2]{ref44}}
		\label{lem.1}
		 Assume that $n\geqslant 2$ and $\pi_i$ is the cofactor of the $i$-th diagonal element of the Laplacian matrix of $(\mathcal{G},(D_{ij})_{n \times n})$. Then the following identity holds:\par
		\begin{equation*}
			\sum_{i=1}^{n}\sum_{j=1}^{n}\pi_iD_{ij}F_{ij}(x_i,x_j)=\sum_{\mathcal{Q}\in\mathbb{Q}}\omega(\mathcal{Q})\sum_{(s,r)\in E(\mathcal{C}_{\mathcal{Q}})}F_{sr}(x_s,x_r).
		\end{equation*}
		Here, $F_{ij}(x_i,x_j),i,j\in\mathcal{N}$ are arbitrary functions. $\mathbb{Q}$ is the set of all spanning unicyclic graphs of $(\mathcal{G},(D_{ij})_{n\times n})$. $\omega(\mathcal{Q})$ is the weight of $\mathcal{Q}$ and $\mathcal{C}_{\mathcal{Q}}$ denotes the directed cycle of $\mathcal{Q}$. In particular, if $(\mathcal{Q},(D_{ij})_{n\times n})$ is strongly connected, then $\pi_i>0$ for $i=1,2,\cdots,n$.
	\end{lem}
	\begin{lem}\textup{\cite{ref43}}
		\label{lem.2}
		For all $m\in \mathcal{S}$, assume function $\psi(t)$ is continuous and nonnegative when $t\in \left[-\overline{\tau},+\infty\right)$, and satisfies the following condition:\par
		\begin{equation*}
			\begin{cases}
				\dot{\psi(t)}\leqslant -q_1\psi(t)+q_3\sup\limits_{-\overline{\tau}\leqslant s\leqslant 0}\psi(t+s), & t \in \left[t_{\tilde{m}}, s_{\tilde{m}}\right)\\
				\dot{\psi(t)}\leqslant q_2\psi(t)+q_3\sup\limits_{-\overline{\tau}\leqslant s\leqslant 0}\psi(t+s), & t \in \left[s_{\tilde{m}},t_{\tilde{m}+1}\right),
			\end{cases}
		\end{equation*}
		where $q_1,q_2,q_3$ are constants, and for all $\tilde{m}\in \mathbb{N}$, there exists a constant $\Psi=\limsup\limits_{\tilde{m}\to \infty}\dfrac{t_{\tilde{m}+1}-s_{\tilde{m}}}{t_{\tilde{m}+1}-t_{\tilde{m}}}\in (0,1)$ such that $q_1>q_3\geqslant 0, q_1+q_2>0, q_5=q_4-(q_1+q_2)\Psi>0$, then\par
		\begin{equation*}
			\psi(t)\leqslant \sup_{-\overline{\tau}\leqslant s\leqslant0}\psi(s)\exp{\{-q_5t}\},
		\end{equation*}
		where $q_4$ is the unique positive solution of $q_4-q_1+q_3\exp{\{q_4\overline{\tau}\}}=0$.
	\end{lem}
	\begin{lem}\textup{\cite{ref40}}
		\label{lem.3}
		Let $V_i(e_i(t),t,k)\in C^{2,1}(\mathbb{R}^m\times\mathbb{R_+}\times\mathcal{S}; \mathbb{R_+})$ and $\tau_1,\tau_2$ be bounded stop-ing times such that $0\leqslant\tau_1\leqslant\tau_2$ a.s. If $V(x(t),t,r(t))$ and $\mathcal{L}V(x(t),t,r(t))$ etc, are bounded on $t\in\left[\tau_1, \tau_2\right]$ with probability one, then\par 
		\begin{equation*}
			\mathbb{E}V(x(\tau_2),\tau_2, r(\tau_2))=\mathbb{E}V(x(\tau_1),\tau_1, r(\tau_1))+\mathbb{E}\int_{\tau_1}^{\tau_2}\mathcal{L}V(x(s),s,r(s))\mathrm{d}s.
		\end{equation*}
	\end{lem}
	The above definitions, hypotheses, and lemmas establish the theoretical framework for the subsequent analysis. The definitions formulate the generalized outer synchronization and topology identification objectives, while the hypotheses provide the required regularity and identifiability conditions. Moreover, the graph-theoretic and interval-wise analytical tools introduced in the lemmas will be used to construct a global Lyapunov function and handle the switching differential inequalities induced by aperiodic intermittent control. On this basis, the main synchronization and topology identification criteria are derived in the following section.

	\section{Main results}
	\indent
	\par 
	In this section, under Hypothesis \ref{hyp.4}, graph-theoretical approaches and stochastic analysis techniques are utilized to establish generalized outer synchronization between the drive and response networks. Subsequently, topology identification criteria of SMWCNs with time-varying delays under the AIAC are developed based on the synchronization results.\par 
	If $r(t)=k\in\mathcal{S}$, the AIAC and updating laws are designed as follows:\par 
	\begin{equation}
		\label{AIAC}
		u_i(t)=
		\begin{cases}
			\begin{aligned}
				&\mathcal{D}\phi_{i}(x_i)f_i(x_i(t),k)-g_i(\phi_i(x_i(t)),k)+\mathcal{I}_i(t,k)-d_i(t)e_i(t)\\&+\mathcal{D}\phi_i(x_i)\sum_{m\in\mathcal{S}}C_m(k)\sum_{j\in\mathcal{N}}{b}^{(m)}_{ij}\Gamma^{(m)}_1H^{(m)}(x_j(t),x_j(t-\tau_m(t)),k)\\&-\sum_{m\in\mathcal{S}}C_m(k)\sum_{j\in\mathcal{N}}b^{(m)}_{ij}\Gamma^{(m)}_2H^{(m)}(\phi_j(x_j(t)),\phi_j(x_j(t-\tau_m(t))),k),  & t \in \left[t_{\widetilde{m}}, s_{\widetilde{m}}\right)\\
				&\mathcal{D}\phi_{i}(x_i)f_i(x_i(t),k)-g_i(\phi_i(x_i(t)),k)+\mathcal{I}_i(t,k)\\&+\mathcal{D}\phi_i(x_i)\sum_{m\in\mathcal{S}}C_m(k)\sum_{j\in\mathcal{N}}b^{(m)}_{ij}\Gamma^{(m)}_1H^{(m)}(x_j(t),x_j(t-\tau_m(t)),k)\\&-\sum_{m\in\mathcal{S}}C_m(k)\sum_{j\in\mathcal{N}}b^{(m)}_{ij}\Gamma^{(m)}_2H^{(m)}(\phi_j(x_j(t)),\phi_j(x_j(t-\tau_m(t))),k),  & t \in \left[s_{\widetilde{m}},t_{\widetilde{m}+1}\right)
			\end{aligned}
		\end{cases}
	\end{equation}\\
	\begin{equation}
		\label{updating laws}
		\begin{aligned}
			&\dot{d_i(t)}=
			\begin{cases}
				p_i(k)\gamma_{i}e^{\delta(t-t_{\widetilde{m}})}e^\top_i(t) e_i(t)  & t \in \left[t_{\widetilde{m}}, s_{\widetilde{m}}\right)\\
				0  & t \in \left[s_{\widetilde{m}},t_{\widetilde{m}+1}\right)
			\end{cases}\\
			&\dot{b}^{(m)}_{ij}(t)=-p_i(k)\varpi^{(m)}_{ij}\mathcal{D}\phi_i(x_i)C_m(k)e^{\delta(t-t_{\widetilde{m}})}\Gamma^{(m)}_1H^{(m)}(x_j(t),x_j(t-\tau_m(t)),k)e^\top_i(t),
		\end{aligned}
	\end{equation}
	where $\varpi^{(m)}_{ij}$, $\gamma_{i}$, $p_i(k)(i,j\in \mathcal{N}, m\in \mathcal{S})$ are arbitrarily positive constant. Let ${c}^{(m)}_{ij}={b}^{(m)}_{ij}-a^{(m)}_{ij}$, denote $\overline{p_i}$ and $\underline {p_i}$ the upper and lower bounds of $p_i(k)$ for all $k\in \mathcal{O}$, respectively.\par 
	For simplicity, we denote
	\begin{align*}
		&D_{ij}=\max\limits_{1\leqslant m\leqslant s}\Biggl\{b^{(m)}_{ij}\Bigg|\lambda_{\max}\Bigl(\dfrac{\Gamma^{(m)}_2+(\Gamma^{(m)}_2)^{\top}}{2}\Bigr)\Bigg|\Biggr\},~~~~i,j=1,2,\cdots,n\\
		&\overline{\alpha}=\max\limits_{i\in\mathcal{N}}\{\alpha_i\},~~ \overline{\xi}=\max\limits_{m\in\mathcal{S},i\in\mathcal{N}}\{\xi^{(m)}_i\},~~ \overline{\beta}=\max\limits_{m\in\mathcal{S}}\{\beta^{(m)}\},~~ \overline{\zeta}=\max\limits_{m\in\mathcal{S},i\in\mathcal{N}}\{\zeta^{(m)}_i\}\\
		&q_1=\min\limits_{i\in\mathcal{N}}\Biggl\{2\Bigl(d^*-\overline{\alpha}-\dfrac{1}{2(1-\overline{\varepsilon})\underline{p_i}}\sum_{m\in\mathcal{S}}\lambda_m-s\overline{\xi}-\big(\dfrac{1}{2}+\overline{\beta}^2\big)\sum_{m\in\mathcal{S}}C_m(k)\sum_{j\in\mathcal{N}}D_{ij}-\dfrac{1}{2}\imath\rho^*\dfrac{\overline{p_i}}{\underline{p_i}}\Bigr), \delta\Biggr\}\\
		&q_2=\max\limits_{i\in\mathcal{N}}\Biggl\{2\Bigl(\overline{\alpha}+\dfrac{1}{2(1-\overline{\varepsilon})\underline{p_i}}\sum_{m\in\mathcal{S}}\lambda_m+s\overline{\xi}+\big(\dfrac{1}{2}+\overline{\beta}^2\big)\sum_{m\in\mathcal{S}}C_m(k)\sum_{j\in\mathcal{N}}D_{ij}+\dfrac{1}{2}\imath\rho^*\dfrac{\overline{p_i}}{\underline{p_i}}\Bigr), \delta\Biggr\}\\
		&q_3=\max\limits_{i\in\mathcal{N}}\Biggl\{2\Bigl(s\overline{\zeta}+\overline{\beta}^2\sum_{m\in\mathcal{S}}C_m(k)\sum_{j\in\mathcal{N}}D_{ij}-\dfrac{1-\overline{\varepsilon}}{2\overline{p_i}}\sum_{m\in\mathcal{S}}\lambda_me^{-\delta\tau_m(t)}\Bigr),1\Biggr\}.
	\end{align*}
	\begin{thm}
		\label{thm.1}
		Assume that Hypotheses \ref{hyp.1}--\ref{hyp.4} hold and $(\mathcal{G},(a^{(m)}_{ij})_{n\times n})(m\in\mathcal{S})$ is strongly connected. If the design parameters satisfy $q_1>q_3\geqslant 0, q_1+q_2>0, q_5=q_4-(q_1+q_2)\Psi>0$, 	where $q_4$ is the unique positive solution of $q_4-q_1+q_3\exp\!\left(q_4\overline{\tau}\right)=0$, then the error network is exponentially stable in mean square under the AIAC \eqref{AIAC} and updating laws \eqref{updating laws}. Moreover, the drive and response networks achieve generalized outer synchronization almost surely, the unknown weighted topologies $(\mathcal{G},(a^{(m)}_{ij})_{n\times n})(m\in\mathcal{S})$ are identified with probability one.
	\end{thm}
	\begin{proof}
		For clarity, we divide the proof into the following steps to establish generalized outer synchronization between the drive and response networks and derive the topology identification criterion by combining the graph-theoretic method with stochastic analysis techniques.\par
		\noindent\textbf{Step 1}: Consider the appropriate vertex Lyapunov functions:
		\begin{equation*}
			V_i(e_i(t),t,k)=V_{i1}+V_{i2}+V_{i3}+V_{i4},~~~ i\in\mathcal{N}, k\in\mathcal{O}, ~~~t\in \left[t_{\widetilde{m}}, t_{\widetilde{m}+1}\right),
		\end{equation*}
		where 
		\begin{equation*}
			\begin{aligned}
				&V_{i1}=\dfrac{1}{2}p_i(k)e^\top_i(t)e_i(t),\\
				&V_{i2}=\dfrac{1}{2}\sum_{m\in\mathcal{S}}\sum_{j\in\mathcal{N}}\dfrac{1}{\varpi^{(m)}_{ij}}(b^{(m)}_{ij}(t)-a^{(m)}_{ij})^2e^{-\delta(t-t_{\widetilde{m}})},\\
				&V_{i3}=\dfrac{1}{2\gamma_{i}}(d_i(t)-d^*)^2e^{-\delta(t-t_{\widetilde{m}})},\\
				&V_{i4}=\dfrac{1}{2(1-\overline{\varepsilon})}\sum_{m\in\mathcal{S}}\lambda_m\int_{t-\tau_m(t)}^{t}e^{-\delta(t-s)}e^{\top}_i(s)e_i(s)\mathrm{d}s,
			\end{aligned}
		\end{equation*}
		in which $d^*$ is a large enough positive number, $\lambda_m>0$ is an auxiliary parameter associated with the $m$-th time-varying delay. \par
		From \eqref{updating laws} and \eqref{e_i(t)}, we obtain the following error system for $t\in\left[t_{\widetilde{m}}, s_{\widetilde{m}}\right)$:
		\begin{equation}
			\begin{aligned}
				\label{e_i}
				\mathrm{d}e_i(t)=
				&\Biggl[\widetilde{g_i}(e_i(t),k)+\mathcal{D}\phi_i(x_i)\sum_{m\in\mathcal{S}}C_m(k)\sum_{j\in\mathcal{N}}c^{(m)}_{ij}\Gamma^{m}_1H^{(m)}(x_j(t),x_j(t-\tau_m(t)),k)\\
				&-d_i(t)e_i(t)+\sum_{m\in\mathcal{S}}C_m(k)\sum_{j\in\mathcal{N}}b^{(m)}_{ij}(t)\Gamma^{(m)}_2\widetilde{H}^{(m)}(e_j(t),e_j(t-\tau_m(t)),k)\Biggr]\mathrm{d}t\\
				&+\sum_{m\in\mathbb{S}}h^{(m)}_{i}(e_i(t),e_i(t-\tau_m(t)),k)\mathrm{\mathbb{B}}(t),~~i\in \mathcal{N}.
			\end{aligned}
		\end{equation}\par
		\noindent\textbf{Step 2}: Calculate the differential operator $\mathcal{L}$ acting on $V_i$ by \eqref{e_i}:
		\begin{align*}
			\mathcal{L}V_i(e_i(t),t,k)=& 
			p_i(k)e^{\top}_i(t)\Biggl[\widetilde{g_i}(e_i(t),k)+\sum_{m\in\mathcal{S}}C_m(k)\sum_{j\in\mathcal{N}}b^{(m)}_{ij}(t)\Gamma^{(m)}_2\widetilde{H}^{(m)}(e_j(t),e_j(t-\tau_m(t)),k)\Biggr]\\
			&-\dfrac{\delta}{2}\sum_{m\in\mathcal{S}}\sum_{j\in\mathcal{N}}\dfrac{1}{\varpi^{(m)}_{ij}}(b^{(m)}_{ij}(t)-a^{(m)}_{ij})^2e^{-\delta(t-t_{\widetilde{m}})}\\
			&-p_i(k)d^*e^{\top}_i(t)e_i(t)-\dfrac{\delta}{2\gamma_{i}}(d_i(t)-d^*)^2e^{-\delta(t-t_{\widetilde{m}})}+\dfrac{1}{2(1-\overline{\varepsilon})}\sum_{m\in\mathcal{S}}\lambda_me^{\top}_i(t)e_i(t)\\
			&-\dfrac{(1-\dot{\tau_m(t))}}{2(1-\overline{\varepsilon})}\sum_{m\in\mathcal{S}}\lambda_me^{-\delta\tau_m(t)}e^{\top}_i(t-\tau_m(t)e_i(t-\tau_m(t)))\\
			&-\dfrac{\delta}{2(1-\overline{\varepsilon})}\sum_{m\in\mathcal{S}}\lambda_m\int_{t-\tau_m(t)}^{t}e^{-\delta(t-s)}e^{\top}_i(s)e_i(s)\mathrm{d}s\\
			&+\dfrac{1}{2}p_i(k)tr\Biggl[\Bigl(\sum_{m\in\mathbb{S}}h^{(m)}_{i}(e_i(t),e_i(t-\tau_m(t)),k)\Bigr)^{\top}\Bigl(\sum_{m\in\mathbb{S}}h^{(m)}_{i}(e_i(t),e_i(t-\tau_m(t)),k)\Bigr)\Biggr]\\
			&+\dfrac{1}{2}\sum_{l\in\mathcal{O}}\rho_{kl}p_i(l)e^{\top}_i(t)e_i(t)\\
			&\hspace{-12pt}\leqslant p_i(k)\alpha_ie^{\top}_i(t)e_i(t)+p_i(k)e^{\top}_i(t)\sum_{m\in\mathcal{S}}\sum_{j\in\mathcal{N}}C_m(k)b^{(m)}_{ij}\Gamma^{(m)}_2\beta^{(m)}\bigl(|e_j(t)|+|e_j(t-\tau_m(t))|\bigr)\\
			&+p_i(k)\sum_{m\in\mathcal{S}}\Bigl(\xi^m_ie^{\top}_i(t)e_i(t)+\varsigma^m_ie^{\top}_i(t-\tau_m(t))e_i(t-\tau_m(t))\Bigr)-p_i(k)d^*e^{\top}_i(t)e_i(t)\\
			&-\dfrac{\delta}{2}\sum_{m\in\mathcal{S}}\sum_{j\in\mathcal{N}}\dfrac{1}{\varpi^{(m)}_{ij}}(b^{(m)}_{ij}(t)-a^{(m)}_{ij})^2e^{-\delta(t-t_{\widetilde{m}})}-\dfrac{\delta}{2\gamma_{i}}(d_i(t)-d^*)^2e^{-\delta(t-t_{\widetilde{m}})}\\
			&-\dfrac{\delta}{2(1-\overline{\varepsilon})}\sum_{m\in\mathcal{S}}\lambda_m\int_{t-\tau_m(t)}^{t}e^{-\delta(t-s)}e^{\top}_i(s)e_i(s)\mathrm{d}s\\
			&-\dfrac{(1-\dot{\tau_m(t))}}{2(1-\overline{\varepsilon})}\sum_{m\in\mathcal{S}}\lambda_me^{-\delta\tau_m(t)}e^{\top}_i(t-\tau_m(t)e_i(t-\tau_m(t)))\\
			&+\dfrac{1}{2(1-\overline{\varepsilon})}\sum_{m\in\mathcal{S}}\lambda_me^{\top}_i(t)e_i(t)\\
			&+\dfrac{1}{2}\sum_{l\in\mathcal{O}}\rho_{kl}p_i(l)e^{\top}_i(t)e_i(t).
		\end{align*}\par 
		Let $F_{ij}(e_i(t),e_j(t),k)=\bigl(\beta^{(m)}\bigr)^2p_i(k)\Bigl(|e_j(t)|^2-|e_i(t)|^2+|e_j(t-\tau_m(t))|^2-|e_i(t-\tau_m(t))|^2\Bigr)$, then, it holds that
		\begin{align*}
			\mathcal{L}V_i(e_i(t),t,k)\leqslant &p_i(k)\Biggl[-d^*+\alpha_i+\dfrac{1}{2(1-\overline{\varepsilon})}\sum_{m\in\mathcal{S}}\dfrac{\lambda_m}{p_i(k)}+\sum_{m\in\mathcal{S}}\xi^{(m)}_i+\biggl(\dfrac{1}{2}+\bigl(\beta^{(m)}\bigr)^2\biggr)\sum_{m\in\mathcal{S}}C_m(k)\sum_{j\in\mathcal{N}}D_{ij}\\
			&+\dfrac{1}{2}\sum_{l\in\mathcal{O}}\dfrac{p_i(l)}{p_i(k)}\rho_{kl}\Biggr]e^{\top}_i(t)e_i(t)\\
			&-\dfrac{\delta}{2}\sum_{m\in\mathcal{S}}\sum_{j\in\mathcal{N}}\dfrac{1}{\varpi^{(m)}_{ij}}(b^{(m)}_{ij}(t)-a^{(m)}_{ij})^2e^{-\delta(t-t_{\widetilde{m}})}\\
			&
			-\dfrac{\delta}{2\gamma_{i}}(d_i(t)-d^*)^2e^{-\delta(t-t_{\widetilde{m}})}\\
			&-\dfrac{\delta}{2(1-\overline{\varepsilon})}\sum_{m\in\mathcal{S}}\lambda_m\int_{t-\tau_m(t)}^{t}e^{-\delta(t-s)}e^{\top}_i(s)e_i(s)\mathrm{d}s\\
			&+p_i(k)\Biggl[\sum_{m\in\mathcal{S}}\varsigma^{(m)}_i+\bigl(\beta^{(m)}\bigr)^2\sum_{m\in\mathcal{S}}C_m(k)\sum_{j\in\mathcal{N}}D_{ij}-\dfrac{1}{2}\sum_{m\in\mathcal{S}}\dfrac{\lambda_m}{p_i(k)}e^{-\delta\tau_m(t)}\Biggr]\\
			&\times e^{\top}_i(t-\tau_m(t))e_i(t-\tau_m(t))\\
			&+\sum_{m\in\mathcal{S}}C_m(k)\sum_{j\in\mathcal{N}}D_{ij}F_{ij}(e_i(t),e_j(t),k)\\
			&\hspace{-12pt}\leqslant-q_1V_i(e_i(t),t,k)+q_3V_i(e_i(t-\tau_m(t)),t-\tau_m(t),k)\\
			&+\sum_{m\in\mathcal{S}}C_m(k)\sum_{j\in\mathcal{N}}D_{ij}F_{ij}(e_i(t),e_j(t),k).
		\end{align*}
		\par
		When $t\in\left[s_{\widetilde{m}}, t_{\widetilde{m}+1}\right)$, following the same procedure and using \eqref{AIAC} and \eqref{updating laws}, we can get that
		\begin{equation*}
			\begin{aligned}
				\mathcal{L}V_i(e_i(t),t,k)&\leqslant q_2V_i(e_i(t),t,k)+q_3V_i(e_i(t-\tau_m(t)),t-\tau_m(t),k)\\
				&+\sum_{m\in\mathcal{S}}C_m(k)\sum_{j\in\mathcal{N}}D_{ij}F_{ij}(e_i(t),e_j(t),k).
			\end{aligned}
		\end{equation*}\par 
		Here, we select a sufficiently large and appropriate $d^*$ such that $q_1>q_3\geqslant 0, q_1+q_2>0, q_5=q_4-(q_1+q_2)\Psi>0$, where $q_4$ is the unique positive solution of $q_4-q_1+q_3\exp{\{q_4\sigma\}}=0$. Consequently, the differential generator of vertex Lyapunov
		functions $V_i(i\in\mathcal{N})$ satisfies different differential inequalities over the control and
		rest intervals.\par
		\noindent\textbf{Step 3}: Construct global Lyapunov function $V$ of SMWCNs and calculate $\mathcal{L}V$.\par
		Define
		\begin{equation}
			V(e(t),t,k)=\sum_{i\in\mathcal{N}}\pi_iV_i(e_i(t),t,k),
		\end{equation}
		where $\pi_i$ is the cofactor of the $i$-th diagonal element of the Laplacian matrix of $(\mathcal{G},(D_{ij})_{n\times n})$. Then, it is easy to yield that\par 
		\begin{equation}
			\mathcal{L}V\leqslant
			\begin{cases}
				\begin{aligned}
					&-q_1V(e(t),t,k)+q_3V(e(t-\tau_m(t)),t-\tau_m(t),k)\\
					&+\sum_{m\in\mathcal{S}}C_m(k)\sum_{i\in\mathcal{N}}\sum_{j\in\mathcal{N}}\pi_iD_{ij}F_{ij}(e_i(t),e_j(t),k), &t\in \left[t_{\widetilde{m}}, s_{\widetilde{m}}\right)\\
					&q_2V(e(t),t,k)+q_3V(e(t-\tau_m(t)),t-\tau_m(t),k)\\
					&+\sum_{m\in\mathcal{S}}C_m(k)\sum_{i\in\mathcal{N}}\sum_{j\in\mathcal{N}}\pi_iD_{ij}F_{ij}(e_i(t),e_j(t),k), &t\in \left[s_{\widetilde{m}},t_{\widetilde{m}+1}\right).
				\end{aligned}
			\end{cases}
		\end{equation}\par
		From Lemma \ref{lem.1}, one can get
		\begin{align*}
			\sum_{m\in\mathcal{S}}C_m(k)&\sum_{i\in\mathcal{N}}\sum_{j\in\mathcal{N}}\pi_iD_{ij}F_{ij}(e_i(t),e_j(t),k)\\
			&=\sum_{m\in\mathcal{S}}C_m(k)\sum_{i\in\mathcal{N}}\sum_{j\in\mathcal{N}}\pi_iD_{ij}\bigg[\bigl(\beta^{(m)}\bigr)^2p_i(k)\bigl(Z^{(m)}_j-Z^{(m)}_i\bigr)\bigg]\\
			&\leqslant\sup_{i\in\mathcal{N},k\in\mathcal{O}}p_i(k)\sum_{m\in\mathcal{S}}C_m(k)\bigl(\beta^{(m)}\bigr)^2\sum_{i\in\mathcal{N}}\sum_{j\in\mathcal{N}}\pi_iD_{ij}\bigg[Z^{(m)}_j-Z^{(m)}_i\bigg]\\
			&=\sup_{i\in\mathcal{N},k\in\mathcal{O}}p_i(k)\sum_{m\in\mathcal{S}}C_m(k)\bigl(\beta^{(m)}\bigr)^2\sum_{\mathcal{Q}\in\mathbb{Q}}\omega(\mathcal{Q})\sum_{(s,r)\in E(\mathcal{C}_{\mathcal{Q}})}\bigg[Z^{(m)}_r-Z^{(m)}_s\bigg]=0,
		\end{align*}
		where $Z^{(m)}_{\diamond}=\|e_{\diamond}(t)\|^2+\|e_{\diamond}(t-\tau_m(t))\|^2$($\diamond=i,j$). Then, we have
		\begin{equation}
			\label{LV}
			\mathcal{L}V\leqslant
			\begin{cases}
				\begin{aligned}
					&-q_1V(e(t),t,k)+q_3V(e(t-\tau_m(t)),t-\tau_m(t),k), &t\in \left[t_{\widetilde{m}}, s_{\widetilde{m}}\right)\\
					&q_2V(e(t),t,k)+q_3V(e(t-\tau_m(t)),t-\tau_m(t),k), &t\in \left[s_{\widetilde{m}},t_{\widetilde{m}+1}\right).
				\end{aligned}
			\end{cases}
		\end{equation}\par
		\noindent\textbf{Step 4}: Establish the mean-square exponential stability of the error system \eqref{e_i}.\par
		By Lemma \ref{lem.3} and the differential inequality obtained in Step~3, we have
		\begin{equation*}
			\dfrac{\mathrm{d}\mathbb{E}V(e(t),t,r(t))}{\mathrm{d}t}\leqslant
			\begin{cases}
				\begin{aligned}
					&-q_1\mathbb{E}V(e(t),t,r(t))+q_3\sup_{-\overline{\tau}\leqslant s\leqslant0}\mathbb{E}V(e(t+s),t+s,r(t+s)), &t\in \left[t_{\widetilde{m}}, s_{\widetilde{m}}\right)\\
					&q_2\mathbb{E}V(e(t),t,r(t))+q_3\sup_{-\overline{\tau}\leqslant s\leqslant0}\mathbb{E}V(e(t+s),t+s,r(t+s)), &t\in \left[s_{\widetilde{m}},t_{\widetilde{m}+1}\right).
				\end{aligned}
			\end{cases}
		\end{equation*}\par
		Lemma \ref*{lem.2} indicates that
		\begin{equation}
			\label{11}
			\mathbb{E}V(e(t),t,r(t))\leqslant\sup\limits_{-\overline{\tau}\leqslant s\leqslant0}\mathbb{E}V(e(s),s,r(s))\exp\{-q_5t\}.
		\end{equation}
		Furthermore, Since $\pi_i>0$ and $p_i(k)>0$ for all $i\in\mathcal{N}$ and $k\in\mathcal{O}$, the global Lyapunov function satisfies
		\begin{equation}
			\label{12}
			V(e(t),t,k) \geqslant \dfrac{1}{2}\min\limits_{i\in\mathcal{N},k\in\mathcal{O}}\{\pi_ip_i(k)\}|e(t)|^2 \triangleq \dfrac{1}{2}\Theta|e(t)|^2.
		\end{equation}
		Combining \eqref{11} and \eqref{12}, we obtain
		\begin{equation}
			\mathbb{E}|e(t)|^2 \leqslant \dfrac{2}{\Theta}\sup_{-\overline{\tau}\leqslant s\leqslant 0}\mathbb{E}V(e(s),s,r(s))\exp\{-q_5t\}.
		\end{equation}
		Therefore, the error system \eqref{e_i} is
		exponentially stable in mean square. That is, the drive network \eqref{eq.1} and the response network \eqref{eq.2} achieve generalized outer synchronization in the mean-square sense under the AIAC \eqref{AIAC} and updating laws \eqref{updating laws}.\par
		\noindent\textbf{Step 5}: Establish the almost-sure exponential stability of the error system \eqref{e_i} and complete the topology identification.\par
		Through \cite[Th. 5.9]{ref40}, based on the mean-square exponential stability obtained in Step~4, and by applying the Burkholder--Davis--Gundy inequality, Chebyshev's inequality, and the Borel--Cantelli lemma, we further conclude that the error system \eqref{e_i} is almost surely exponentially stable, namely,
		\begin{equation*}
			\limsup_{t\to\infty}
			\frac{1}{t}\log|e(t)|<-\dfrac{q_5}{2},
			\qquad \text{a.s.}
		\end{equation*}\par
		Therefore, the synchronization errors $e_i(t)$ and their delayed terms $e_i(t-\tau_m(t))$ converge exponentially to zero. That is, the drive-response networks achieve generalized outer synchronization almost surely. Furthermore, it follows from the boundedness of the Lyapunov function and updating laws \eqref{updating laws} that each topology estimate $b_{ij}^{(m)}(t)$ converges to a finite limit. Specifically, when $t$ approaches infinity, we have $\lim\limits_{t \to \infty}e_i(t)=0 	(i=1,2,\cdots,n)$. Hypothesis \ref{hyp.4} implies that $\lim\limits_{t \to \infty}c^{(m)}_{ij}(t)=0$ for $i,j\in \mathcal{N}$,$m\in\mathcal{S}$. Thus, the unknown weighted topological structures $\bigl(\mathcal{G},a^{(m)}_{ij}\bigr)$ of the drive network are successfully identified with probability one. This completes the proof.\par
	\end{proof}
	\begin{rem}
		The proposed controller integrates two essential design mechanisms. First, the feedback controller is activated during the control intervals and suspended during the remaining intervals without requiring a fixed control period. Second, following the generalized outer synchronization framework in \cite{ref27}, the terms involving $\mathcal{D}\phi_i(x_i)$ are introduced to compensate for the drive-network dynamics and coupling terms transformed by the prescribed nonlinear mapping. Moreover, the updating law of $b_{ij}(t)$ is selected to cancel the corresponding terms involving the topology estimation error $c_{ij}(t)$ in the derivative of the Lyapunov function.
	\end{rem}
	\begin{rem}
		Due to the complexity of the error network (6), it is difficult to construct a global Lyapunov function directly. Following the graph-theoretic method in \cite{ref44}, we construct the global Lyapunov function by the weighted summation of vertex Lyapunov function in the form of $V=\sum_{i\in\mathcal N}\pi_iV_i$, where $\pi_i$ is the cofactor of the $i$-th diagonal element of the Laplacian matrix of $(\mathcal G,(D_{ij})_{n\times n})$. Since the corresponding digraph is strongly connected, $\pi_i>0$ for all $i\in\mathcal N$. Thus, the graph-theoretic method provides an indirect way to construct the global Lyapunov function and reduces the computational
		complexity of the synchronization and topology identification.
	\end{rem}
	\begin{rem}
		Existing studies on topology identification under intermittent control address both deterministic and stochastic networks. To clarify the differences among the related methods, the following comparisons are given.
		\begin{enumerate}
			\item In \cite{ref42}, periodic intermittent control was employed to identify the topology of deterministic complex networks. Since the state trajectories are differentiable in the deterministic framework, the Lyapunov method can be applied
			directly. However, stochastic disturbances make the state trajectories nondifferentiable, and hence the corresponding deterministic analysis cannot be directly extended to stochastic networks.
			\item Under continuous control, the negative  feedback acts over the entire time horizon, and thus the topology-identification criteria of stochastic networks can be established by the stochastic LaSalle's invariance principle (SLIP)
			\cite{ref32,ref37}. Under intermittent control,
			however, the negative feedback is absent during the rest intervals, so SLIP is no longer directly applicable. Reference \cite{ref36} established criteria for complete outer synchronization and topology identification without relying on SLIP. In contrast, this paper considers generalized outer synchronization and employs an aperiodic intermittent
			adaptive controller. By combining the graph-theoretic method, stochastic analysis, and aperiodic intermittent stability theory \cite{ref43}, the topology-identification criteria are established without relying on SLIP.
		\end{enumerate}
	\end{rem}

	\section{Numerical examples}
	\indent
	\par
	This section presents a numerical example to demonstrate the effectiveness of the proposed aperiodic intermittent adaptive control(AIAC) scheme for generalized outer synchronization and topology identification of SMWCNs with time-varying delays.\par
	We consider the SMWCNs with 8 nodes, 2 states and 2 coupling types(i.e. $n=8$, $\imath=2$, $s=2$). Let $r(t)$ be a continuous-time Markov chain on the state space $\mathcal{S}=\{1,2\}$, independent of the standard Brownian motion $\mathbb{B}(t)$. The Markov switching chain’s generator is
	\[
	\Upsilon=(\rho_{kl})_{2\times2}=
	\begin{pmatrix}
		-0.08&0.08\\
		0.06&-0.06
	\end{pmatrix}.
	\]
	\begin{figure}[htpb]
		\centering
		\includegraphics[width=9cm]{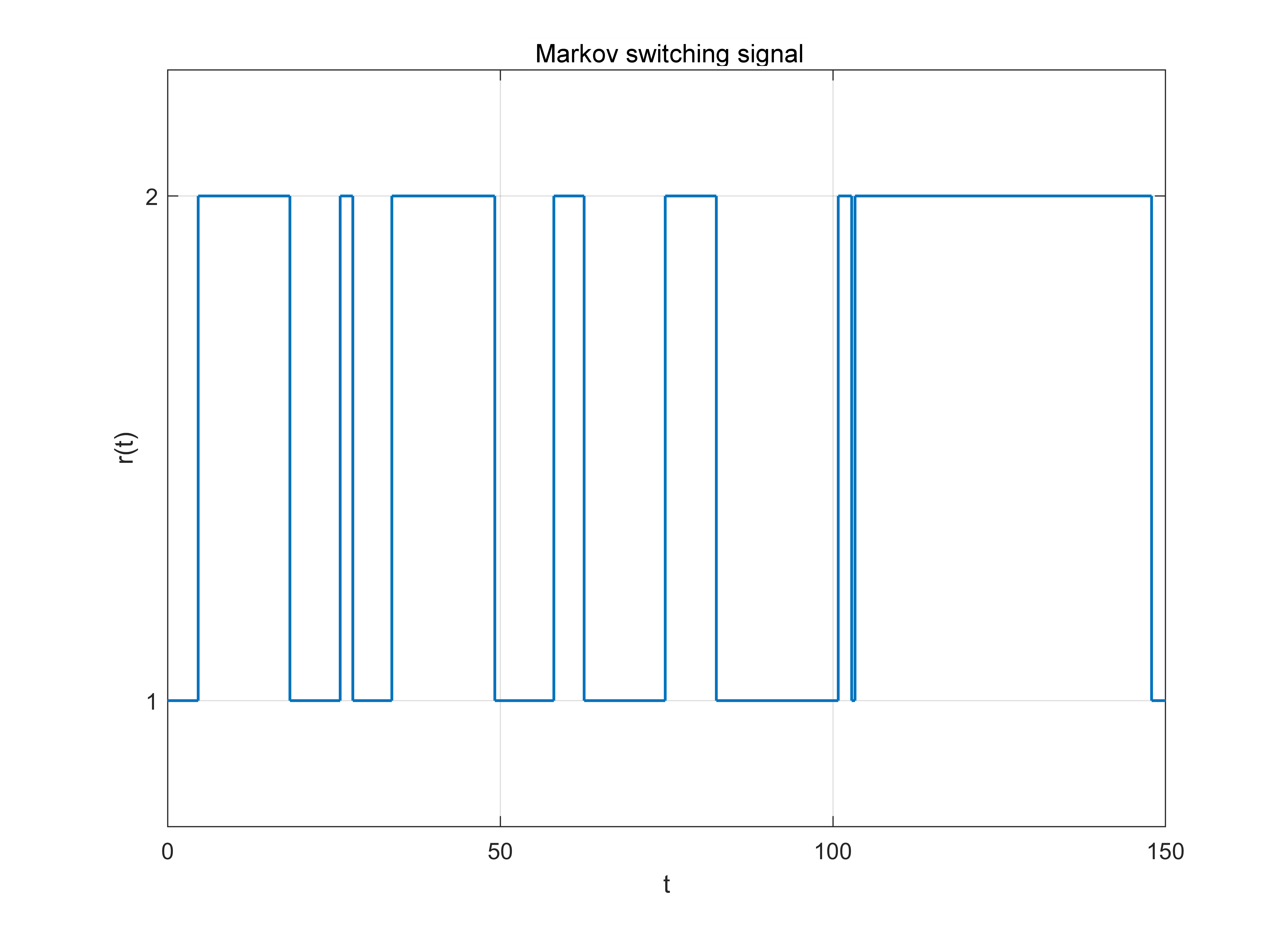}
		\vspace{0cm}
		\caption{Sample path of the switching process $r(t)$. which switches between modes 1 and 2.}
		\label{fig.1}
	\end{figure}
	The diagonal entries have been selected so that every row sum is zero, as required for a valid continuous-time Markov switching chain's generator. The sample path of $r(t)$ is displayed in Fig \ref{fig.1}. The drive and response networks share this switching signal, so their nodal dynamics evolve under the same stochastic mode at each time.\par
	For the drive network \eqref{eq.1}, each node switches between the four-dimensional hyperchaotic Lorenz \cite{ref48} and Lü systems:
	\[
	f_i(x_i, 1)=
	\begin{bmatrix}
		a_1(x_{i2}-x_{i1})\\
		c_1x_{i1}-x_{i2}-x_{i1}x_{i3}+x_{i4}\\
		x_{i1}x_{i2}-b_1x_{i3}\\
		-d_1x_{i1}
	\end{bmatrix},~~
	f_i(x_i,2)=
	\begin{bmatrix}
		a_2(x_{i2}-x_{i1})+x_{i4}\\
		-x_{i1}x_{i3}+c_2x_{i2}\\
		x_{i1}x_{i2}-b_2x_{i3}\\
		x_{i1}x_{i3}+d_2x_{i4}
	\end{bmatrix},
	\]
	where $x_i=(x_{i1}, x_{i2}, x_{i3}, x_{i4})^{\top}\in \mathbb{R}^4$, $a_1=10, b_1=\dfrac{8}{3}, c_1=28, d_1=5, a_2=36, b_2=3, c_2=20, d_2=-0.8$. Correspondingly, the dynamics of each node in the response network switches between the three-dimensional Lorenz and Lü systems according to the same Markov chain $r(t)\in \mathcal{S}=\{1,2\}$:
	\[
	g_i(x_i, 1)=
		\begin{bmatrix}
		a_3(y_{i2}-y_{i1})\\
		c_3y_{i1}-y_{i2}-y_{i1}y_{i3}\\
		y_{i1}y_{i2}-b_3y_{i3}
	\end{bmatrix},~~
	g_i(x_i,2)=
	\begin{bmatrix}
		a_4(y_{i2}-y_{i1})\\
		-y_{i1}y_{i3}+c_4y_{i2}\\
		y_{i1}y_{i2}-b_4y_{i3}
	\end{bmatrix},
	\]
	where $y_i=(y_{i1}, y_{i2}, y_{i3})^{\top}\in \mathbb{R}^3$, $a_3=10, b_3=\dfrac{8}{3}, c_3=28, a_4=36, b_4=3, c_4=20$. Since the Lorenz and Lü attractors are bounded, the node dynamics satisfy Hypothesis \ref{hyp.2} on the
	corresponding bounded absorbing domains \cite{ref47}.\par
	The prescribed mapping $\phi_i: \mathbb{R}^4\rightarrow \mathbb{R}^3$ is $\phi_i(x_i)=Px_i=(2x_{i1},x_{i2}+x_{i3},x_{i4})^{\top}$, $P\in \mathbb{R}^{3\times4}$, then\par 
		\begin{equation*}
		\mathcal{D}\phi_i(x_i)=
		\begin{pmatrix}
			2 & 0 & 0 & 0\\
			0 & 1 & 1 & 0\\
			0 & 0 & 0 & 1
		\end{pmatrix}
		, ~~i=1,2,\cdots,4.		
	\end{equation*}
	Accordingly, the generalized synchronization error is $e_i(t)=y_i(t)-\phi_i(x_i(t))$. Thus, $e_i(t)\to 0$
	means that the response network asymptotically tracks a prescribed three-dimensional image of the four-dimensional drive network; it does not reproduce the drive state component by component.\par
\begin{figure}
		\centering
		\includegraphics[width=13cm]{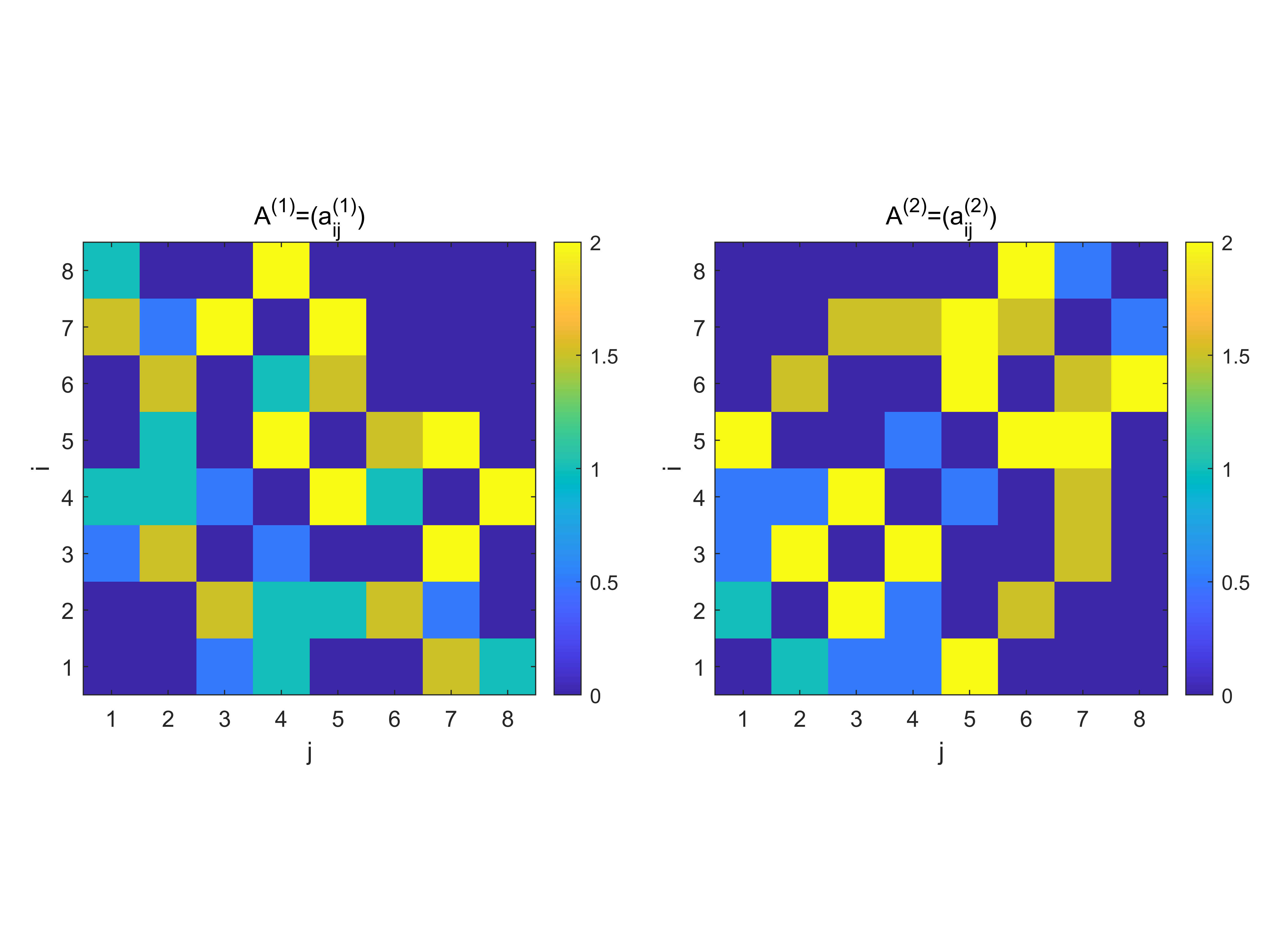}
		\vspace{-2cm}
		\caption{Weight matrices of $A^{(1)}=(a^{(1)}_{ij})_{8\times 8}$ and $A^{(2)}=(a^{(2)}_{ij})_{8\times 8}$.}
		\label{fig.2}
	\end{figure}

	We assume that the drive network \eqref{eq.1} is a Watts-Strogatz(WS) small-world network, where $K$ denotes the number of neighbors of each vertex and $p$ denotes the probability of reconnecting edges. The parameters corresponding to the first and second coupling weights are $K=4$, $p=0.8$ and $K=4$, $p=0.4$, respectively. Fig \ref{fig.2} provides a visual representation of the two true topological structures. It can be observed that the two coupling types have different connection patterns and weight distributions.\par
	The functions and parameters associated with drive network \eqref{eq.1} are listed in Table \ref{tab.1}. The trigonometric coupling functions act componentwise and satisfy the required Lipschitz condition. The noise intensity functions are linear in the current and delayed states, and the error diffusion vanishes when both the current and delayed synchronization errors are zero. The delays satisfy $0\leq\tau_m(t)\leq\bar{\tau}=0.05$ and $0\leq\dot{\tau}_m(t)<1$, ensuring Hypothesis~1. Heterogeneous inner-coupling matrices are used for the two coupling channels.\par
	\begin{table*}[!t]
		\centering
		\caption{Selection of coupling functions, noise intensity functions, time-varying delays, and inner-coupling matrices}
		\label{tab.1}
		\renewcommand{\arraystretch}{1.25}
		\setlength{\tabcolsep}{6pt}
		\footnotesize
		\begin{tabularx}{0.96\textwidth}{
				>{\centering\arraybackslash}p{4cm}
				>{\centering\arraybackslash}p{0.5cm}
				>{\centering\arraybackslash}p{0.3cm}
				>{\centering\arraybackslash}p{4.5cm}
				>{\centering\arraybackslash}p{4.5cm}
			}
			\toprule
			\textbf{Category}
			& $\bm{m}$
			& $\bm{k}$
			& \centering\textbf{Function or matrix}
			& \centering\textbf{Corresponding bound or description}
			\tabularnewline
			\midrule
			
			\multirow{4}{*}{$H^{(m)}(x_i(t),x_i\bigl(t-\tau_m(t)\bigr),k)$}
			& 1 & 1
			& $0.4\sin x_i(t)+\sin x_i\bigl(t-\tau_1(t)\bigr)$
			& \multirow{4}{*}{$\bar{\beta}=1$}
			\tabularnewline
			
			& 1 & 2
			& $0.4\cos x_i(t)+\cos x_i\bigl(t-\tau_1(t)\bigr)$
			&
			\tabularnewline
			
			& 2 & 1
			& $0.4\cos  x_i(t)+\cos x_i\bigl(t-\tau_2(t)\bigr)$
			&
			\tabularnewline
			
			& 2 & 2
			& $0.4\sin  x_i(t)+\sin x_i\bigl(t-\tau_2(t)\bigr)$
			&
			\tabularnewline
			\addlinespace[3pt]
			
			\multirow{4}{*}{$\delta_i^{(m)}(x_i(t),x_i\bigl(t-\tau_1(t)\bigr),k)$}
			& 1 & 1
			& $0.020x_i(t)+0.010x_i\bigl(t-\tau_1(t)\bigr)$
			& \multirow{4}{*}{
				$\bar{\xi}=4\times10^{-4},\quad
				\bar{\zeta}=10^{-4}$}
			\tabularnewline
			
			& 1 & 2
			& $0.015x_i(t)+0.008x_i\bigl(t-\tau_1(t)\bigr)$
			&
			\tabularnewline
			
			& 2 & 1
			& $0.018x_i(t)+0.010x_i\bigl(t-\tau_2(t)\bigr)$
			&
			\tabularnewline
			
			& 2 & 2
			& $0.016x_i(t)+0.008x_i\bigl(t-\tau_2(t)\bigr)$
			&
			\tabularnewline
			\addlinespace[3pt]
			
			\multirow{2}{*}{$\tau_m(t)$}
			& 1 & --
			& $0.04+0.01\bigl(1-e^{-0.2t}\bigr)$
			& $\bar{\tau}_1=0.05,\quad
			\sup\limits_{t\geqslant0}\dot{\tau}_1(t)=0.0020$
			\tabularnewline
			
			& 2 & --
			& $0.03+0.01\bigl(1-e^{-0.25t}\bigr)$
			& $\bar{\tau}_2=0.04,\quad
			\sup\limits_{t\geqslant0}\dot{\tau}_2(t)=0.0025$
			\tabularnewline
			\addlinespace[3pt]
			
			\multirow{2}{*}{$\Gamma_{\ell}^{(m)}$}
			& 1 & --
			&
			$\displaystyle
			\Gamma_1^{(1)}
			=
			\begin{bmatrix}
				0.8 & 0   & 0   & 0   \\
				0   & 0.6 & 0   & 1   \\
				1   & 0   & 0.7 & 0   \\
				0   & 0   & 0   & 0.5
			\end{bmatrix}$
			&
			$\displaystyle
			\Gamma_2^{(1)}
			=
			\operatorname{diag}(0.04,0.03,0.02)$
			\tabularnewline
			
			& 2 & --
			&
			$\displaystyle
			\Gamma_1^{(2)}
			=
			\operatorname{diag}(0.6,0.8,0.5,0.7)$
			&
			$\displaystyle
			\Gamma_2^{(2)}
			=
			\operatorname{diag}(0.03,0.04,0.025)$
			\tabularnewline
			
			\bottomrule
		\end{tabularx}
	\end{table*}
	Drive network \eqref{eq.1} and response network \eqref{eq.2} can reach outer synchronization under the AIAC \eqref{AIAC} and updating laws \eqref{updating laws} by Theorem \ref{thm.1}.	In the numerical simulations, let $\theta_i=0.31(i-1)$, where $i=1,2,\ldots,8$. The initial state of the $i$th node in the drive network is chosen as $x_i(0)=\left[1.1+0.12i, 0.8\cos\theta_i, 1.2+0.1\sin\theta_i, 0.35\cos(2\theta_i)\right]^{\mathrm T}$. The nonzero initial synchronization error is given by $	e_i(0)=\left[0.45\cos\theta_i, -0.35\sin(\theta_i+0.2), -0.30\cos(\theta_i-0.4)\right]^{\mathrm T}$. Accordingly, the initial state of the $i$th node in the response network is chosen as $y_i(0)=Px_i(0)+e_i(0)$.
	Others, The length of each aperiodic intermittent adaptive control interval is randomly chosen from $[0.18,0.24]$, and the rest ratio $\Psi$ in each control period is randomly chosen from $[0.02,0.04]$. For other parameter values, see the Table \ref{tab.2}--\ref{tab.3}.\par
	\begin{table}
		\centering
		\footnotesize
		\caption{Parameters for the controller, updating laws, and theoretical estimates}
		\label{tab.2}
		\renewcommand{\arraystretch}{1.25}
		\setlength{\tabcolsep}{6pt}
		\begin{tabularx}{\textwidth}{
				>{\centering\arraybackslash}p{0.18\textwidth}
				>{\centering\arraybackslash}p{0.16\textwidth}
				>{\arraybackslash}X}
			\toprule
			\textbf{Parameter}
			& \textbf{Value}
			& \textbf{Description} \\
			\midrule
			
			$d^{*}$
			& $75$
			& Auxiliary design constant in the Lyapunov function \\
			
			$d_i(0)$
			& $30$
			& Initial value of the adaptive control gain \\
			
			$\gamma_i$
			& $0.5$
			& Updating rate of the control gain \\
			
			$\delta$
			& $12$
			& Exponential weighting parameter \\
			
			$\lambda_1$
			& $0.5$
			& \multirow[c]{2}{=}{Young's inequality parameters for the two types of coupling} \\
			
			$\lambda_2$
			& $0.3$
			& \\
			
			$\varpi^{(1)}_{ij}$
			& $0.4$
			& \multirow[c]{2}{=}{Adaptive identification gains for the two network topologies} \\
			
			$\varpi^{(2)}_{ij}$
			& $0.5$
			& \\
			
			$C_m(k)$
			& $\begin{bmatrix}
				0.6  & 0.9  \\
				0.9  & 0.6  
			\end{bmatrix}$
			& Mode-dependent coupling strengths for the two coupling types \\
			
			$\bar{\tau}$
			& 0.05
			& Uniform upper bound of the two time-varying delays \\
			
			$\bar{\alpha}$
			& 60
			& Estimation constant of the node dynamics on a bounded absorbing domain \\
			
			$\bar{\beta}$
			& 1
			& Lipschitz constants of the trigonometric coupling functions \\
			
			$\bar{\xi},\ \bar{\zeta}$
			& $4\times 10^{-4}$,\ $1\times 10^{-4}$
			& Upper bounds of the current-state and delayed-state terms in the noise intensity functions \\
			\bottomrule
		\end{tabularx}
		\centering
		\footnotesize
		\caption{Values of $p_i(k)$ associated with the Markov modes.}
		\label{tab.3}
		\renewcommand{\arraystretch}{1.25}
		\setlength{\tabcolsep}{12pt}
		\begin{tabular}{c*{8}{c}}
			\toprule
			\textbf{Node $i$}
			& $\boldsymbol{1}$
			& $\boldsymbol{2}$
			& $\boldsymbol{3}$
			& $\boldsymbol{4}$
			& $\boldsymbol{5}$
			& $\boldsymbol{6}$
			& $\boldsymbol{7}$
			& $\boldsymbol{8}$ \\
			\midrule
			
			$p_i(1)$
			& $2.5$
			& $4.0$
			& $4.0$
			& $4.0$
			& $4.0$
			& $3.5$
			& $3.5$
			& $2.0$ \\
			
			$p_i(2)$
			& $2.0$
			& $3.4$
			& $2.0$
			& $1.5$
			& $1.9$
			& $2.5$
			& $0.8$
			& $2.0$ \\
			
			\bottomrule
		\end{tabular}
	\end{table}
	According to Fig \ref{fig.2} and the above parameter choices, direct calculation gives $q_1=12.0000$, $q_2=124.530389$ and $q_3=2.416145$. We solve the equation $q_4-q_1+q_3\exp(q_4\bar{\tau})=0$ numerically and have $q_4=8.334705$. Obviously, $q_1>q_3\geqslant 0$, $q_1+q_2>0$,$q_5\geqslant q_4-(q_1+q_2)0.04=2.873490>0$. Thus, all the conditions of Theorem \ref{thm.1} are satisfied, the unknown topological structure $(\mathcal{G},(a^{(m)}_{ij})_{8\times8})(m=1,2)$ of network \eqref{eq.1} can be recovered while generalized outer synchronization is achieved.\par
	\begin{rem}
		Using a common Markov signal for the drive and response nodes avoids the additional effects caused by mode mismatch, allowing the analysis to focus on topology uncertainty, stochastic disturbances, and intermittent control. If the two networks
		were driven by independent modes, the resulting mode mismatch would constitute an additional
		disturbance and would require a different synchronization analysis.
	\end{rem}
	\begin{figure}[htpb]
		\centering
		\includegraphics[width=15cm]{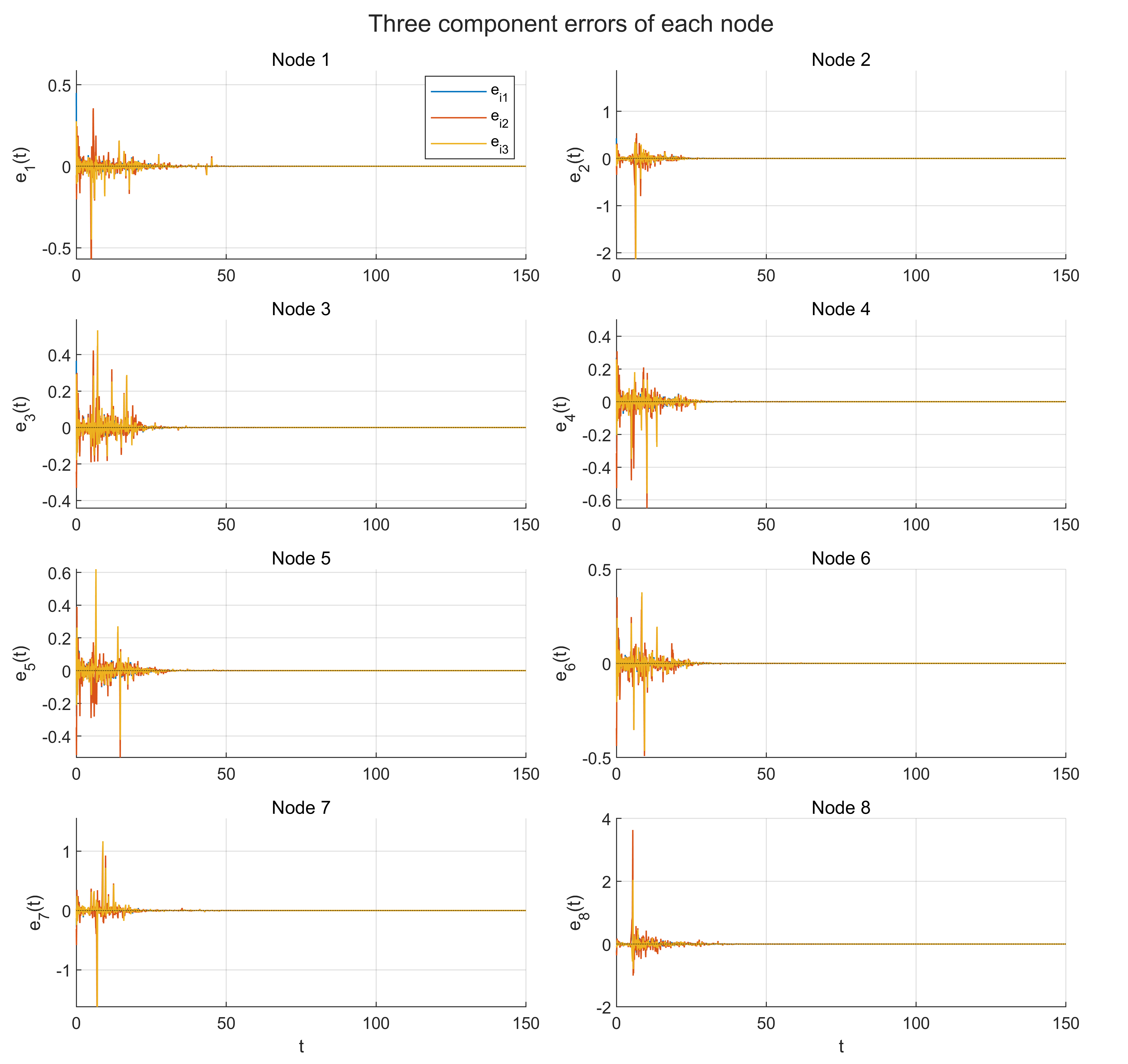}
		\vspace{0cm}
		\caption{Component-wise synchronization errors $e_{i1}(t)$, $e_{i2}(t)$, and $e_{i3}(t)$ of the eight nodes.}
		\label{fig.3}
		\centering
		\begin{minipage}[t]{0.48\textwidth}
			\centering
			\includegraphics[width=\linewidth]{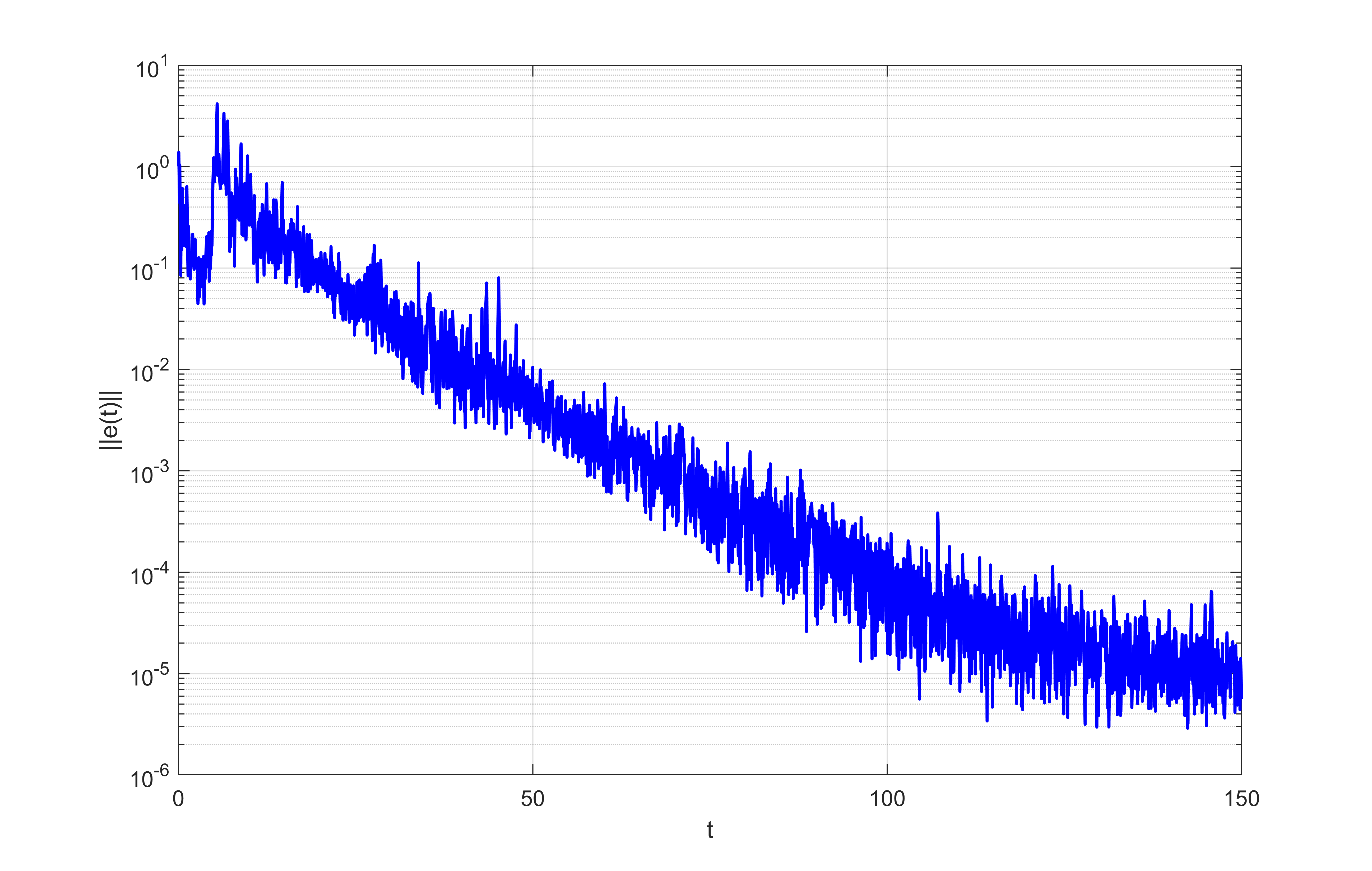}
			\caption{Total synchronization error $E(t)$ of the 
				drive--response networks.}
			\label{fig.4}
		\end{minipage}
		\hfill
		\begin{minipage}[t]{0.48\textwidth}
			\centering
			\includegraphics[width=\linewidth]{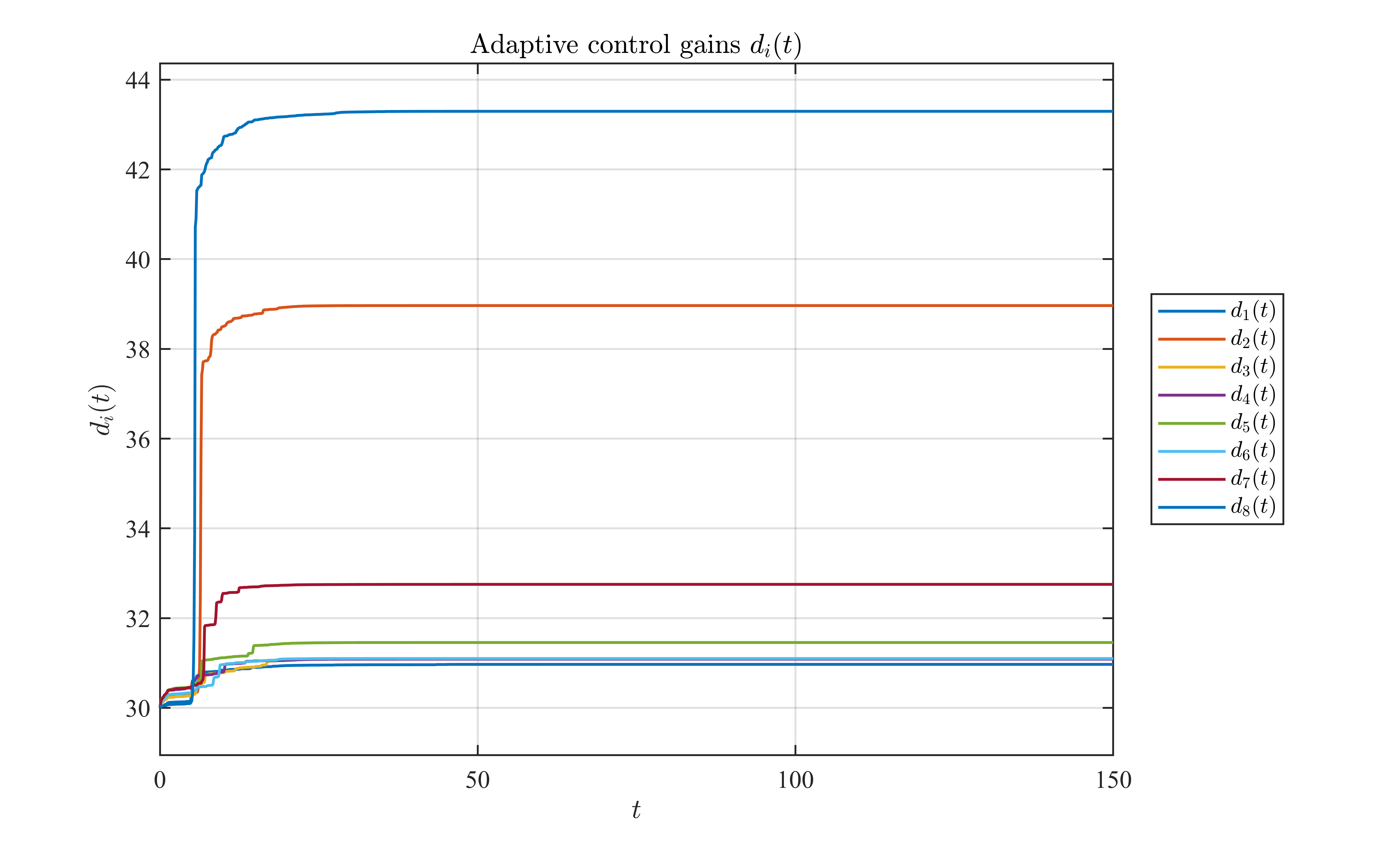}
			\caption{Evolution of the adaptive control gains $d_i(t)$, 
				$i=1,2,\ldots,8$.}
			\label{fig.5}
		\end{minipage}
	\end{figure}
	Fig \ref{fig.3} presents the three error components for all eight nodes. Although the error components exhibit fluctuations of varying magnitudes during the initial stage due to the combined effects of chaotic node dynamics, Markov switching, time-varying delays, and random disturbances, all three components of every node gradually decay and converge to zero under the action of the AIAC.\par
	To further characterize the synchronization performance from the overall network perspective, define 
	\[
	E(t)=|e(t)|=\biggl[\sum_{i=1}^{8}\sum_{\ell=1}^{3}|e_{i\ell}(t)|^2\biggr]^{1/2}.
	\]
	As shown in Fig \ref{fig.4}, after brief fluctuations, the total synchronization error $E(t)$ exhibits an overall exponential decay and eventually approaches a sufficiently small neighborhood of zero. This behavior is consistent with the evolution of the error components of each node shown in Fig \ref{fig.3} and provides numerical verification of the mean-square exponential stability result established in Theorem \ref{thm.1}.\par
	Fig \ref{fig.5} shows the evolution of the adaptive control gains $d_i(t)$, $i=1,2,\ldots,8$. During the initial stage, the relatively large synchronization errors activate the parameter updating laws, causing the control gains to increase adaptively. As the synchronization errors gradually decrease, the adjustment rates of $d_i(t)$ approach zero, and all control gains eventually converge to finite constants. Differences in the state trajectories and synchronization errors among 
	the nodes lead to different limiting values of the control gains.\par
\begin{figure}[htpb]
		\centering
		\includegraphics[width=15cm]{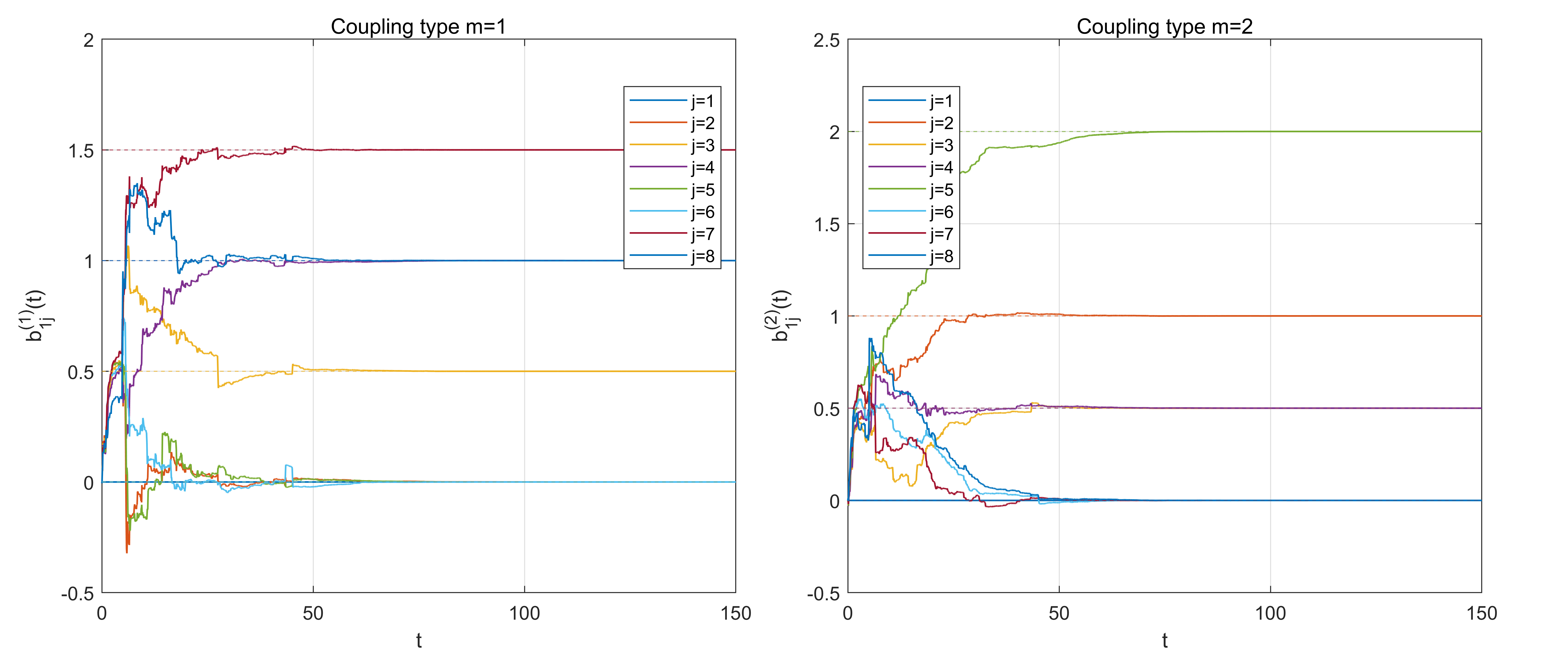}
		\vspace{0cm}
		\caption{Identification results of the two types of topology weights for the fixed node $i=1$.}
		\label{fig.6}
			\centering
		\includegraphics[width=15cm]{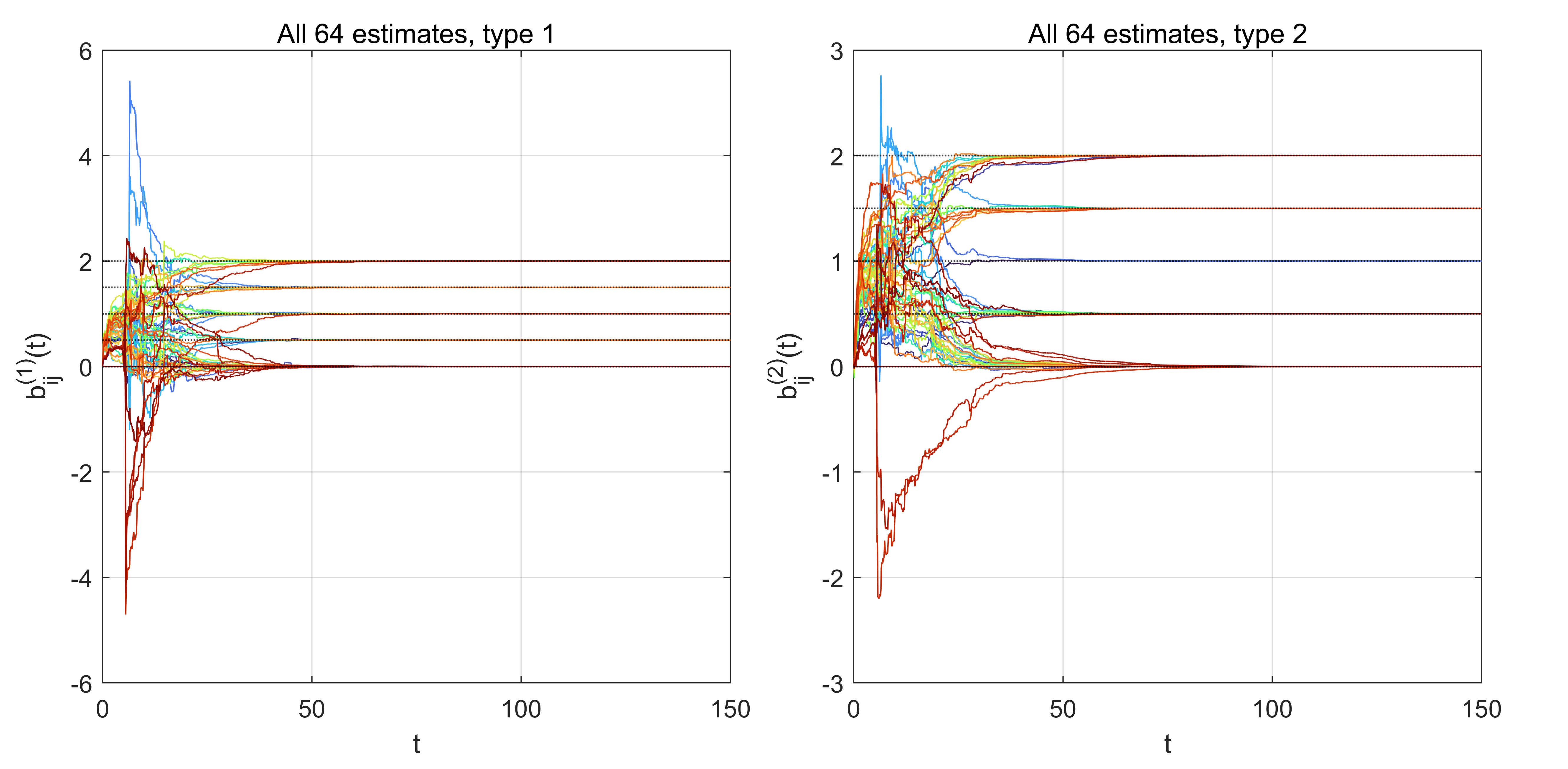}
		\vspace{0cm}
		\caption{Identification results of all topology weights under the two coupling types.}
		\label{fig.7}
		\includegraphics[width=10cm]{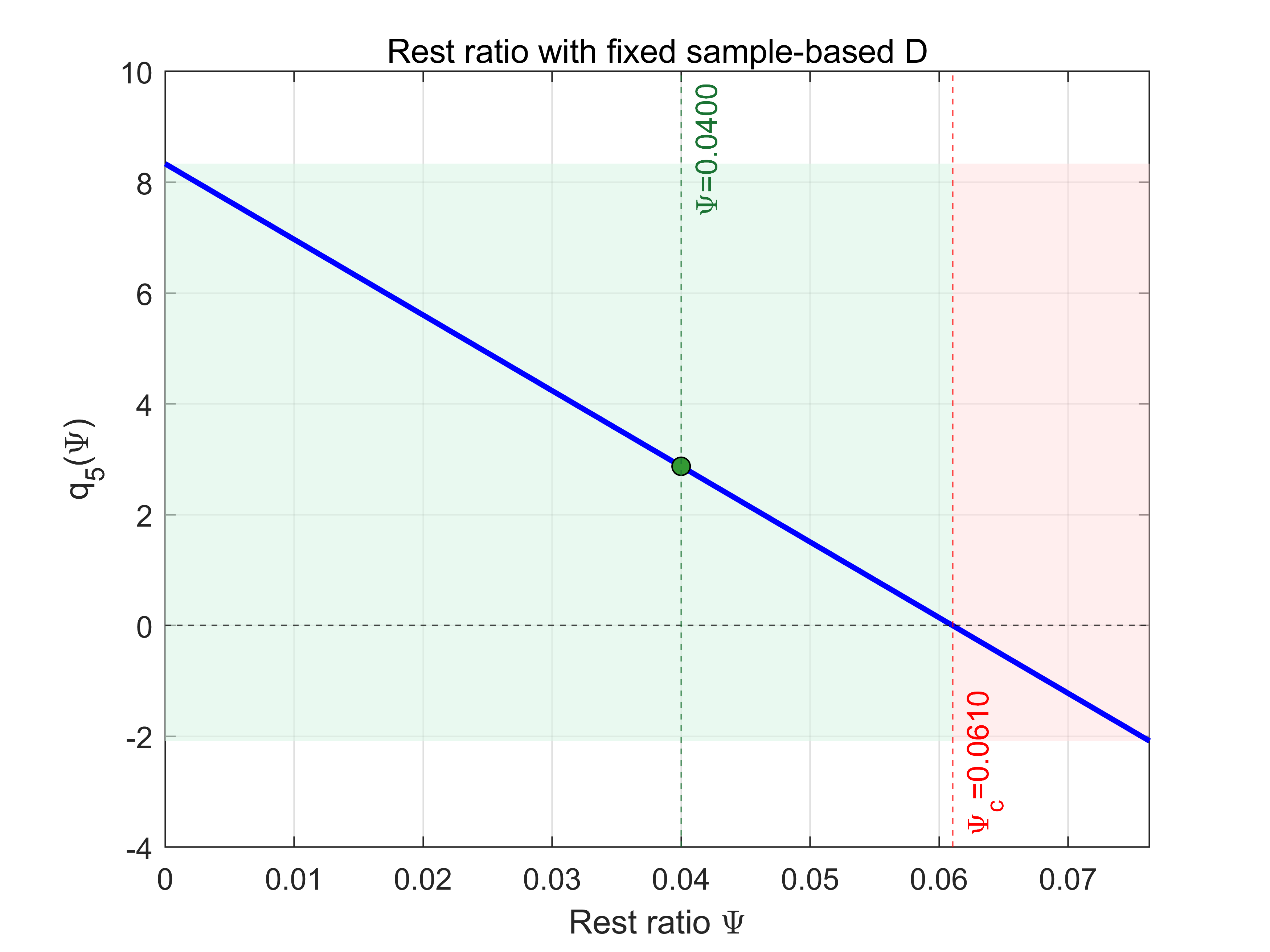}
		\vspace{0cm}
		\caption{Critical relationship between $q_{5}(\Psi)$ and the maximum rest ratio $\Psi$.}
		\label{fig.8}
	\end{figure}

	The effectiveness of Theorem \ref{thm.1} is showed in Fig \ref{fig.3},\ref{fig.6}--\ref{fig.7}. Fig \ref{fig.6} displays the identification results for the two types of topologies with $i=1$ fixed. Fig \ref{fig.6} implies the identification of time-varying coupling topological structure is extremely successful through the AIAC \eqref{AIAC}. 
	Fig \ref{fig.7} further illustrates the evolution of all 64 estimates $b_{ij}^{(m)}(t)$ under the two coupling types. To improve readability, different estimation curves are plotted in different colors. As shown in Fig \ref{fig.7}, all nonzero weights in the two topological structures gradually approach their true values, whereas the estimates corresponding to nonexistent connections converge to zero. By comparison with the true matrices shown in Fig \ref*{fig.2}, it can be observed that the estimated matrices $B^{(1)}(t)$ and $B^{(2)}(t)$ eventually recover $A^{(1)}$ and $A^{(2)}$,
	respectively. These results verify the effectiveness of the proposed method in simultaneously identifying multiple weighted topological structures.\par
	In Fig \ref{fig.8}, the influence of the maximum rest ratio $\Psi$ on the theoretical conditions is investigated, which
	depicts the variation of $q_{5}$ with respect to $\Psi$. Let $\Psi_c=q_4/(q_1+q_2)\approx 0.0610$ denote the critical value of the maximum rest ratio. $0\leq\Psi<\Psi_{c}$, one has $q_{5}>0$, and hence the key condition of Lemma \ref{lem.2} is satisfied. When $\Psi>\Psi_{c}$, this sufficient condition no longer holds.\par
	\begin{rem}
		In this example, we select $\Psi = 0.04$, which falls within the admissible region with a margin of approximately $0.0210$. While appropriately increasing the rest interval can effectively reduce the control cost, it is crucial to note that the rest ratio cannot be indefinitely enlarged. Specifically, it must not exceed the theoretical critical value $\Psi_c$ to satisfy the conditions of Lemma \ref{lem.2}; otherwise, the guaranteed exponential decay of the synchronization error is lost. 
	\end{rem}
	\begin{rem}
		Although the numerical example considers dimensionally mismatched drive and response networks, the proposed framework also includes several conventional network models as special cases. In particular, when $n=m$ and $\phi_i(x_i)=x_i$, the generalized outer synchronization 
		problem reduces to complete outer synchronization between networks of identical dimensions. When $s=1$, the model reduces to a single-weighted network; when $\tau_m(t)=0$, it becomes a delay-free network; when the diffusion terms vanish, the stochastic model reduces to its deterministic counterpart; and when $\Psi=0$, the aperiodically 
		intermittent controller reduces to continuous adaptive control. Hence, the model investigated in this paper provides an extension of several existing synchronization and topology-identification settings.
	\end{rem}
	
	\section{Conclusion}
	\indent
	\par
	This paper investigates the topology identification for SMWCNs  with time-varying delays and Markov switching. Based on the drive–response network framework, a generalized outer synchronization mapping is introduced, and an aperiodic intermittent adaptive controller(AIAC) and topology parameter updating laws are designed. By combining the graph-theoretic method, Lyapunov stability theory, and stochastic analysis techniques, sufficient conditions are established to guarantee the mean-square exponential stability and almost sure exponential stability of the error network, thereby achieving effective identification of the unknown topological structures. In the numerical simulations, an eight-node chaotic network is considered. The network topologies under two coupling types and the Markov switching process are presented, while the synchronization errors, total topology identification errors, and estimates of the topology parameters are illustrated. The simulation results show that all components of the error network gradually converge to zero and that the topology estimates under both coupling types converge to their true values, confirming the correctness of the theoretical results and the effectiveness of the proposed method. This paper mainly considers complete topology identification under Brownian noise, and some of the imposed assumptions remain restrictive. Future work will focus on synchronization and topology identification under Lévy noise or colored noise, partial topology identification, and event-triggered control.
	

\end{document}